\documentclass[11pt,reqno]{amsart}
\usepackage{geometry}
\usepackage{amssymb,enumerate,url}
\usepackage[pagebackref,colorlinks,citecolor=red,linkcolor=blue,urlcolor=cyan]{hyperref}

\numberwithin{equation}{section}
\newtheorem{theorem}{Theorem}[section]
\newtheorem{lemma}[theorem]{Lemma}

\theoremstyle{definition}
\newtheorem{definition}[theorem]{Definition}
\theoremstyle{remark}
\newtheorem{remark}[theorem]{Remark}

\newcommand{\BB}{\mathbb{B}}%
\newcommand{\CC}{\mathbb{C}}%
\newcommand{\RR}{\mathbb{R}}%
\newcommand{\Sp}{\mathbb{S}}%
\newcommand{\calE}{\mathcal{E}}%
\newcommand{\calH}{\mathcal{H}}%
\newcommand{\calI}{\mathcal{I}}%
\newcommand{\calL}{\mathcal{L}}%
\newcommand{\calO}{\mathcal{O}}%
\newcommand{\loc}{\mathrm{loc}}%
\newcommand{\Id}{\operatorname{Id}}%
\newcommand{\Vol}{\operatorname{Vol}}%
\newcommand{\supp}{\operatorname{supp}}%
\newcommand{\hdeth}{\frac{h}{\det h}}%
\newcommand{\dd}{\mathrm{d}}% differentiation
\newcommand{\dV}{\mathrm{d}V}% volume form
\newcommand{\pd}{\partial}% partial differentiation
\newcommand{\ru}{\mathrm{u}}% vector u
\newcommand{\rv}{\mathrm{v}}% vector v
\newcommand{\rM}{\mathrm{M}}% matrix M
\newcommand{\Vf}{V_\mathrm{f}} % finite part of V
\newcommand{\eps}{\varepsilon}%
\newcommand{\ddbar}{\sqrt{-1}\partial\bar{\partial}}%
\newcommand{\inner}[1]{\langle#1\rangle}%
\newcommand{\Inner}[1]{{\langle\!\langle}#1{\rangle\!\rangle}}%
\renewcommand{\geq}{\geqslant}%
\renewcommand{\leq}{\leqslant}%

\title[Griffiths Positivity and Optimal $L^2$ Extensions]{Griffiths Positivity and Optimal $L^2$ Extensions for $L^2$-Optimal Singular Hermitian Metrics}

\author{Zhuo LIU}
\address{Mathematical Science Research Center, Chongqing University of Technology, Chongqing 400054, China.}
\email{liuzhuo@amss.ac.cn; liuzhuo@cqut.edu.cn}

\author{Wang XU}
\address{School of Mathematics, Sun Yat-sen University, Guangzhou 510275, China}
\email{xuwang@amss.ac.cn; xuwang6@mail.sysu.edu.cn}

\author{Xujun ZHANG}
\address{School of Mathematics, Guangxi University, Nanning 530004, China}
\address{Guangxi Center for Mathematical Research, Guangxi University, Nanning 530004, China}
\address{Tianyuan Mathematical Center in Southwest China, Guangxi Base, Nanning 530004, China}
\email{xujunzhang@amss.ac.cn}


\thanks{The authors are supported by National Key R\&D Program of China (No. 2024YFA1015200) and National Natural Science Foundation of China (No. 12501101, No. 12501102, No. 12501107).}

\begin{document}

\begin{abstract}
A singular Hermitian metric on a holomorphic vector bundle is called $L^2$-optimal if $\bar{\pd}$-equations for bundle-valued $(n,1)$-forms are solvable with optimal $L^2$-estimates. We prove that $L^2$-optimal singular Hermitian metrics are Griffiths semi-positive under some mild regularity assumptions. We also establish an optimal $L^2$ extension theorem for holomorphic vector bundles equipped with $L^2$-optimal singular Hermitian metrics.
\end{abstract}

\maketitle

\section{Introduction} \label{Sec:Intro}

Plurisubharmonicity and Griffiths/Nakano positivity play fundamental roles in several complex variables and complex geometry, yielding numerous important results, including H\"ormander's $L^2$ existence theorem (\cite{Dem82, Hor65}), Skoda's $L^2$ division theorem (\cite{Sko72, Sko78}), Ohsawa--Takegoshi's $L^2$ extension theorem (\cite{OT87}), and optimal $L^2$ extension theorems (\cite{Blocki13, GuanZhou12, GuanZhou15}). Plurisubharmonic functions, which need not be smooth, offer significant advantages in addressing many problems. Similarly, there has been growing interest in singular Hermitian metrics with positivity properties. 

Let $E$ be a holomorphic vector bundle over a complex manifold $X$. A \textit{singular Hermitian metric} $h$ on $E$ is a measurable map from the base manifold $X$ to the space of non-negative Hermitian forms on the fibers, such that $0<\det h<+\infty$ almost everywhere. It is well-known that a smooth Hermitian metric $h$ is Griffiths semi-positive if and only if $\log|u|_{h^*}$ is plurisubharmonic for any local non-zero holomorphic section $u$ of the dual bundle $E^*$. This characterization naturally leads to a definition of Griffiths positivity for singular Hermitian metrics, which has proven to be very useful.

\begin{definition}[\cite{BP08, PT18, Rau15}]
Let $(E,h)$ be a holomorphic vector bundle equipped with a singular Hermitian metric. We say that $(E,h)$ is \textit{Griffiths semi-negative} if $\log|u|_h$ is plurisubharmonic for any local non-zero holomorphic section $u$ of $E$. We say that $(E,h)$ is \textit{Griffiths semi-positive} if the dual bundle $(E^*,h^*)$ is Griffiths semi-negative.
\end{definition}

In many problems, we need to consider the stronger notion of Nakano positivity. Hence it is natural to seek a definition of Nakano positivity for singular Hermitian metrics. However, Raufi \cite{Rau15} pointed out that the Chern curvature current of a Griffiths semi-positive singular Hermitian metric need not have measure coefficients.

Recently, Deng, Ning, Wang, Zhang, Zhou \cite{DNW21, DNWZ23, DWZZ24} established the converse $L^2$ theory by giving characterizations of plurisubharmonicity and Griffiths/Nakano positivity in terms of various $L^2$ conditions for $\bar{\pd}$. These characterizations avoid differentiating the metric, thereby providing workable definitions of various notions of positivity for singular Hermitian metrics. For more results on characterizations of positivity, we refer the reader to \cite[etc]{DNW21, DNWZ23, DWZZ24, DengZhang21, HosonoInayama, Inayama21, Inayama22, LMNZ1, LMNZ2, InayamaMatsumura, LZ26, Mat26, Watanabe} and references therein. 

\begin{definition}[{\cite{DNWZ23, Inayama22, LXYZ26}}] \label{Def:L2Opt}
Let $E$ be a holomorphic vector bundle over a complex manifold $X$ of dimension $n$. A singular Hermitian metric $h$ on $E$ is said to be \textit{$L^2$-optimal} if the following condition holds:

for any Stein domain $\Omega\subset X$ such that $E|_\Omega$ is trivial, any K\"ahler metric $\omega$ on $\Omega$, any smooth strictly plurisubharmonic function $\psi$ on $\Omega$, and any $\bar{\pd}$-closed $v\in C_{(n,1)}^\infty(\Omega,E)$, there exists $u \in L^2(\Omega,K_X\otimes E;\omega,h,\psi)$ such that $\bar{\pd}u=v$ and 
\begin{equation*}
    \int_\Omega |u|_{\omega,h}^2 e^{-\psi} \dV_\omega \leq \int_\Omega \inner{[\ddbar\psi\otimes\Id_E,\Lambda_\omega]^{-1}v,v}_{\omega,h} e^{-\psi} \dV_\omega,
\end{equation*}
provided that the right-hand side is finite.
\end{definition}

It is well-known that Nakano semi-positive smooth Hermitian metrics are $L^2$-optimal (\cite{Dem82}). Conversely, Deng--Ning--Wang--Zhou \cite{DNWZ23} showed that $L^2$-optimal smooth Hermitian metrics are Nakano semi-positive. Motivated by this characterization, in \cite[etc]{Inayama22, LXYZ26}, a singular Hermitian metric is called \textit{Nakano semi-positive} if it is Griffiths semi-positive and $L^2$-optimal. Subsequently, numerous classical results have been extended to the setting of holomorphic vector bundles equipped with Nakano semi-positive singular Hermitian metrics.

In the smooth case, Nakano positivity implies Griffiths positivity. In the singular case, Griffiths positivity is taken as part of the definition of Nakano positivity. This treatment provides some convenience in handling singular Hermitian metrics. However, one might suspect that Griffiths positivity is superfluous.

Deng--Ning--Wang \cite[Remark 1.9]{DNW21} asked \textit{whether a continuous function, when regarded as a singular Hermitian metric on the trivial line bundle, is plurisubharmonic if it is $L^2$-optimal}. Inayama \cite[Question 7.3]{Inayama22} also posed the question \textit{whether the $L^2$-optimal condition implies Griffiths semi-positivity}. Recently, Liu \cite{Liu25, Liu25v2} obtained affirmative answers to these questions under certain regularity assumptions.

As the first main result, we prove that $L^2$-optimal singular Hermitian metrics are Griffiths semi-positive under some mild regularity assumptions. Therefore, we provide another affirmative answer to Inayama's question.

Recall that a function $u:\Omega\subset\CC^n\to[-\infty,+\infty)$ is called \textit{strongly upper semi-continuous} if
$$ \varlimsup_{x\in \Omega\setminus S, x\to x_0} u(x) = u(x_0) $$
for any $x_0\in \Omega$ and any subset $S\subset \Omega$ of measure zero. Clearly, strong upper semi-continuity implies the usual upper semi-continuity. It is also known that plurisubharmonic functions are strongly upper semi-continuous. Let $(E,h)$ be a holomorphic vector bundle equipped with a singular Hermitian metric. We say that $h$ is \textit{(strongly) upper semi-continuous} if $|u|_h$ is (strongly) upper semi-continuous for any local holomorphic section $u$ of $E$.

For any Griffiths semi-positive singular Hermitian metric $h$, it is clear that $h^*$ is strongly upper semi-continuous. Therefore, we assume this regularity condition in our theorem. We also impose a condition on the multiplier submodule sheaf (see Definition \ref{Def:calEh}) to rule out the degenerate cases (such as $h=\operatorname{diag}(1,\infty)$ on $\underline{\CC}^2$).

\begin{theorem}\label{Thm:GrifPos}
Let $E$ be a holomorphic vector bundle over a connected complex manifold $X$. Let $h$ be a singular Hermitian metric on $E$ such that $h^*$ is strongly upper semi-continuous and $\calE(h)_x=\calO(E)_x$ for some $x\in X$. If $h$ is $L^2$-optimal, then $h$ is Griffiths semi-positive.
\end{theorem}

\begin{remark}
In Theorem \ref{Thm:GrifPos}, if ``strongly upper semi-continuous" is replaced by ``locally bounded", then a standard convolution technique shows that there exists a Griffiths semi-positive singular Hermitian metric $\hat{h}$ on $E$ such that $\hat{h}=h$ almost everywhere.
\end{remark}

By a characterization of Griffiths positivity due to Deng--Ning--Wang--Zhou \cite{DNWZ23}, to prove Theorem \ref{Thm:GrifPos}, it suffices to establish an optimal $L^2$ extension result for $L^2$-optimal singular Hermitian metrics. To this end, we adopt the approach of Berndtsson--Lempert \cite{BL16}, with some modifications made by Li--Meng--Ning--Zhou \cite{LMNZ2}. We also use some ideas from Li--Xu--Zhou \cite{LiXuZhou} to handle the technical details. 

Extending the arguments used to prove Theorem \ref{Thm:GrifPos}, we further establish a general optimal $L^2$ extension theorem for holomorphic vector bundles equipped with $L^2$-optimal singular Hermitian metrics.

\begin{theorem} \label{Thm:OptExt}
Let $X$ be a connected Stein manifold of dimension $n$, equipped with a K\"ahler metric $\omega$. Let $E\to X$ be a holomorphic vector bundle of rank $r\geq1$, endowed with an $L^2$-optimal singular Hermitian metric $h$. Assume that $h^*$ is strongly upper semi-continuous and $\calE(h)_x=\calO(E)_x$ for some $x\in X$. Let $\psi$ be a plurisubharmonic function on $X$.

Let $s=(s_1,\ldots,s_m)$ be a tuple of holomorphic functions on $X$, where $1\leq m\leq n$. Assume that $S:=\{s=0\}\neq\emptyset$ and $\dd s_1\wedge\cdots\wedge \dd s_m\neq0$ on $S$. Assume that $|s|<1$ on $X$, where $|s|^2=\sum_{\alpha=1}^m|s_\alpha|^2$. Assume that $\det h\not\equiv+\infty$ on each connected component of $S$.

Then for every holomorphic section $f\in H^0(S,(K_X\otimes E)|_S)$ with
\begin{equation*}
	\int_S \frac{|f|_{\omega,h}^2e^{-\psi}}{|\dd s_1 \wedge\cdots\wedge \dd s_m|_\omega^2} \dV_S < +\infty,
\end{equation*}
there exists $F\in H^0(X,K_X\otimes E)$ such that $F|_S=f$ and
\begin{equation*}
	\int_X |F|_{\omega,h}^2e^{-\psi} \dV_\omega \leq \frac{(2\pi)^m}{m!} \int_S \frac{|f|_{\omega,h}^2e^{-\psi}}{|\dd s_1 \wedge\cdots\wedge \dd s_m|_\omega^2} \dV_S.
\end{equation*}
\end{theorem}

The main idea of the proof is the same as that of Theorem \ref{Thm:GrifPos}: we adapt the approach of \cite{BL16} and \cite{LMNZ2}. We also use some techniques from Liu--Xiao--Yang--Zhou \cite{LXYZ26} to overcome the difficulties arising from singular Hermitian metrics. In particular, by Theorem \ref{Thm:GrifPos}, the metric $h$ is Griffiths semi-positive; then we write $h=\frac{h}{\det h}e^{-\phi}$ as in \cite{LXYZ26}, where $\frac{h}{\det h}$ is Griffiths semi-negative and $\phi=-\log\det h$ is plurisubharmonic. We also need a generalized Siu lemma due to Zhou--Zhu \cite{ZhouZhu17} to estimate the limit of certain integrals weighted by the plurisubharmonic function $\phi$.

We also refer the reader to Guan--Mi--Yuan \cite{GMY} for a different approach to singular Nakano positivity and the corresponding optimal $L^2$ extension theorem.

\begin{remark}
Liu--Zhang \cite[Theorem 1.1]{LiuZhang2} showed that the $L^2$-optimal condition implies the classical Skoda $L^2$ division theorem in the line bundle case. Recently, Li--Meng--Ning--Zhou \cite[Theorem 5.1]{LMNZ2} derived an optimal $L^2$ extension theorem from a variant of Skoda's $L^2$ division theorem. These results together suggest an alternative approach to Theorem \ref{Thm:OptExt}, which will be pursued in subsequent work.
\end{remark}

The rest of this article is organized as follows. In \S \ref{Sec:SHM}--\ref{Sec:HELP} and \S \ref{Sec:Siu-lem}, we make some necessary preparations. Then we prove Theorem \ref{Thm:GrifPos} in \S \ref{Sec:Proof1}, and prove Theorem \ref{Thm:OptExt} in \S \ref{Sec:Proof2}.

\textbf{Acknowledgements.} The authors would like to thank Prof. Xiangyu Zhou and Prof. Fusheng Deng for their help and support over the years.

\section{Singular Hermitian Metrics} \label{Sec:SHM}

In this section, we recall some preliminaries on singular Hermitian metrics.

Let $V$ be a finite-dimensional complex vector space. We say that $h:V\times V\to\widehat{\CC}$ is a non-negative Hermitian form on $V$ if there exists a subspace $\Vf \subset V$ (the finite part) such that $h|_{\Vf\times \Vf}$ is a non-negative Hermitian form in the usual sense. For convenience, we set $\inner{v,0}_h=0=\inner{0,v}_h$ for any $v$, and $\inner{v,w}_h=\infty=\inner{w,v}_h$ for any $v\notin\Vf$ and $w\neq0$. Let $V_0 = \{v\in V: \inner{v,w}_h=0,\forall w\in\Vf\}$ be the null space. We take a basis $(e_1,\ldots,e_n)$ of $V$ such that $V_0=\operatorname{Span}(e_1,\ldots,e_k)$ and $\Vf=\operatorname{Span}(e_1,\ldots,e_m)$. Then the matrix representation of $h$ with respect to this basis is
\begin{equation*}
\begin{pmatrix} 0 & 0 & \infty \\ 0 & H & \infty \\ \infty & \infty & \infty \end{pmatrix},
\end{equation*}
where $H$ is an $(m-k)\times(m-k)$ positive definite Hermitian matrix. By saying $\det h<+\infty$, we mean $\Vf=V$. By saying $\det h>0$, we mean $V_0=\{0\}$. When $0<\det h<+\infty$, we say that $h$ is non-degenerate.

We take the dual basis $(e_1^*,\ldots,e_n^*)$ of $V^*$ and define a non-negative Hermitian form $h^*$ on $V^*$ by the matrix representation
\begin{equation*}
	\begin{pmatrix} \infty & \infty & \infty \\ \infty & H^{-1} & 0 \\ \infty & 0 & 0 \end{pmatrix}.
\end{equation*}
Then the finite part of $h^*$ is
\[ \Vf^* = \operatorname{Span}(e_{k+1}^*,\ldots,e_n^*) = \{\xi\in V^*: \xi|_{V_0}\equiv0 \}, \]
and the null space of $h^*$ is 
\[ V_0^* = \operatorname{Span}(e_{m+1}^*,\ldots,e_n^*) = \{\xi\in V^*: \xi|_{\Vf}\equiv0\}. \]
Moreover,
\begin{equation*}
|\xi|_{h^*} = \sup\left\{ |\inner{\xi,v}|: v\in V, |v|_h\leq1 \right\},
\end{equation*}
which shows that $h^*$ is independent of the choice of basis. Clearly, $h^{**}=h$.

Let $E$ be a holomorphic vector bundle over a complex manifold $X$. A singular Hermitian metric $h$ on $E$ is a map from the base manifold $X$ to the space of non-negative Hermitian forms on the fibers (\cite{BP08}). Moreover, we require $0<\det h<+\infty$ almost everywhere and $|f|_h$ be measurable for any local holomorphic section $f$ of $E$.

\begin{lemma} \label{Lem:usc}
Let $E\to X$ be a holomorphic vector bundle equipped with a singular Hermitian metric $h$. If $h^*$ is upper semi-continuous, then $h$ is locally bounded from below by continuous Hermitian metrics.
\end{lemma}

\begin{proof}
 By assuming $h^*$ is upper semi-continuous, we have $|\xi|_{h^*}<+\infty$ for any $\xi\in E^*$. Therefore, $\det h^*<+\infty$ everywhere, and then $\det h>0$ everywhere. We take a local holomorphic frame $(e_1,\ldots,e_r)$ of $E$ on $\Omega\subset X$. We denote by $(e_1^*,\ldots,e_r^*)$ the dual frame. For any $c\in\CC$, the function $|e_i^*+ce_j^*|_{h^*}^2$ is upper semi-continuous, and hence locally bounded from above. By the polarization identity
\begin{equation*}
h_{ij}^* := \inner{e_i^*,e_j^*}_{h^*} = \frac{1}{4} \sum_{k=0}^3 \sqrt{-1}^k|e_i^*+\sqrt{-1}^ke_j^*|_{h^*}^2,
\end{equation*}
we know that $|h_{ij}^*|$ are locally bounded from above on $\Omega$. Therefore, for any $U\Subset\Omega$, there exists a constant $C_U>0$ such that $h^*\leq C_U\Id$ on $U$. Consequently, $h\geq\Id/C_U$ on $U$. This completes the proof.
\end{proof}

\begin{theorem}[Montel's theorem] \label{Thm:Montel}
Let $X$ be a complex manifold equipped with a continuous volume form $\dV$. Let $E\to X$ be a holomorphic vector bundle equipped with a singular Hermitian metric $h$, which is locally bounded from below by continuous Hermitian metrics. Let $\{U_j\}_{j=1}^\infty$ be a sequence of open subsets of $X$ and $f_j\in H^0(U_j,E)$ be holomorphic sections. Assume that for any relatively compact open set $D\Subset X$, there exist $j_D\in\mathbb{N}_+$ and $C_D\in\RR_+$ such that $D\subset U_j$ and $\int_D |f_j|_h^2 \dV \leqslant C_D$ for any $j\geqslant j_D$. Then there exists a subsequence of $\{f_j\}_{j=1}^\infty$ that converges uniformly on compact subsets of $X$ to some $f\in H^0(X,E)$.
\end{theorem}

\begin{definition}[\cite{Cataldo98}] \label{Def:calEh}
Let $(E,h)$ be a holomorphic vector bundle equipped with a singular Hermitian metric. The multiplier submodule sheaf $\calE(h)$ of $\calO(E)$ associated to $(E,h)$ is the sheaf of germs $f_x \in \calO(E)_x$ such that $|f_x|^2_h$ is integrable in some neighborhood of $x$.
\end{definition}

\begin{lemma}[{\cite[Theorem 1.4]{HosonoInayama}}] \label{Lem:Coherent}
Let $E\to X$ be a holomorphic vector bundle equipped with a singular Hermitian metric $h$. If $h$ is $L^2$-optimal and $h^*$ is upper semi-continuous, then the multiplier submodule sheaf $\calE(h)$ is coherent.
\end{lemma}

\begin{lemma}[{\cite[Proposition 1.3]{Rau15}}] \label{Lem:dethPSH}
Let $E\to X$ be a holomorphic vector bundle equipped with a Griffiths semi-positive singular Hermitian metric $h$. Then the local weight $-\log\det h$ of $(\det E,\det h)$ is plurisubharmonic.
\end{lemma}

\begin{lemma}[{\cite[Lemma 2.10]{LXYZ26}}] \label{Lem:hdeth}
Let $E\to X$ be a holomorphic vector bundle equipped with a Griffiths semi-positive singular Hermitian metric $h$. Then $(E\otimes\det E^*, h\otimes\det h^*)$ is Griffiths semi-negative.
\end{lemma}

\section{A Curvature Estimate} \label{Sec:Curv}

In this section, we prove a crucial estimate for $\ddbar|s|^{2k}$, where $s=(s_1,\ldots,s_m)$ is a tuple of holomorphic functions.

\begin{lemma} \label{Lem:Curv}
Let $s=(s_1,\ldots,s_m)$ be a tuple of holomorphic functions on a domain $U\subset\CC^n$, where $1\leq m\leq n$. Let $k$ be a positive integer and
\[ \rho = |s|^{2k} = (|s_1|^2+\cdots+|s_m|^2)^k. \]
Then
\begin{equation*}
	|\inner{\bar{\pd}\rho,\xi}|^2 \leq \rho \sum_{i,j} \frac{\pd^2\rho}{\pd z_i\pd\bar{z}_j}v_i\overline{v_j}, \quad \forall \xi = \sum_i v_i \dd\bar{z}_i.
\end{equation*}
\end{lemma}

\begin{proof}
Note that the conclusion is a pointwise estimate. We may assume that $s\neq0$ at the point under consideration: otherwise $\rho=0$ and $\bar{\pd}\rho=0$ at the given point, and the desired inequality is trivial. A direct computation gives:
\begin{gather*}
	\frac{\pd\rho}{\pd\bar{z}_j} = k|s|^{2k-2} \sum_\alpha s_\alpha \overline{\frac{\pd s_\alpha}{\pd z_j}}, \\
	\frac{\pd^2\rho}{\pd z_i\pd\bar{z}_j} = k(k-1)|s|^{2k-4} \left(\sum_\alpha \frac{\pd s_\alpha}{\pd z_i} \overline{s_\alpha} \right) \left(\sum_\alpha s_\alpha \overline{\frac{\pd s_\alpha}{\pd z_j}} \right) + k|s|^{2k-2}\sum_\alpha \frac{\pd s_\alpha}{\pd z_i} \overline{\frac{\pd s_\alpha}{\pd z_j}}.
\end{gather*}
We introduce the matrix notation:
\begin{equation*}
	\rv = \big(v_i\big)_i, \quad \beta = \left(\frac{\pd\rho}{\pd\bar{z}_j}\right)_j, \quad \Theta = \left(\frac{\pd^2\rho}{\pd z_i\pd\bar{z}_j}\right)_{i,j},
\end{equation*}
and
\begin{equation*}
	\ru = \left(\sum_\alpha \frac{\pd s_\alpha}{\pd z_i} \overline{s_\alpha} \right)_i, \quad
	\rM = \left(\sum_\alpha \frac{\pd s_\alpha}{\pd z_i} \overline{\frac{\pd s_\alpha}{\pd z_j}}\right)_{i,j}.
\end{equation*}
Here, $\rv,\beta,\ru$ are $n\times1$ vectors and $\Theta,\rM$ are $n\times n$ matrices. We then have
\begin{equation*}
	\beta = k|s|^{2k-2} \overline{\ru}, \quad \Theta = k(k-1)|s|^{2k-4} \ru\ru^* + k|s|^{2k-2} \rM.
\end{equation*}
Clearly, $\rM$ and $\ru\ru^*$ are positive semidefinite, hence so is $\Theta$.

Notice that
\[ \rv^{T}\Theta\overline{\rv} = k(k-1)|s|^{2k-4} |\rv^{T}\ru|^2 + k|s|^{2k-2} \rv^{T}\rM\overline{\rv} , \]
where
\begin{equation*}
	\rv^{T}\rM\overline{\rv} = \sum_{\alpha,i,j} v_i \frac{\pd s_\alpha}{\pd z_i} \overline{\frac{\pd s_\alpha}{\pd z_j}} \overline{v_j} = \sum_\alpha \left| \sum_i v_i \frac{\pd s_\alpha}{\pd z_i} \right|^2.
\end{equation*}
By the Cauchy--Schwarz inequality applied to the sum over $\alpha$,
\begin{equation*}
	|\rv^{T}\ru|^2 = \left|\sum_{i,\alpha} v_i \frac{\pd s_\alpha}{\pd z_i} \overline{s_\alpha} \right|^2
	\leq \sum_\alpha \left|\sum_i v_i \frac{\pd s_\alpha}{\pd z_i}\right|^2 \cdot \sum_\alpha |s_\alpha|^2 = \rv^{T}\rM\overline{\rv} \, |s|^2.
\end{equation*}
Since $\beta = k|s|^{2k-2}\overline{\ru}$, we have
\[ \inner{\bar{\pd}\rho,\xi} = \sum_i \beta_i \overline{v_i} = k|s|^{2k-2}\sum_i \overline{u_i}\,\overline{v_i} = k|s|^{2k-2}\,\overline{\rv^{T}\ru}, \]
so
\begin{equation*}
	|\inner{\bar{\pd}\rho,\xi}|^2 = k^2|s|^{4k-4} |\rv^{T}\ru|^2 .
\end{equation*}
It follows that
\begin{align*}
	\rv^{T}\Theta\overline{\rv} & \geq k(k-1)|s|^{2k-4} |\rv^{T}\ru|^2 + k|s|^{2k-4} |\rv^{T}\ru|^2 \\
	& = k^2|s|^{2k-4} |\rv^{T}\ru|^2 = |s|^{-2k} |\inner{\bar{\pd}\rho,\xi}|^2,
\end{align*}
and then
\begin{equation*}
	|\inner{\bar{\pd}\rho,\xi}|^2 \leq |s|^{2k} \rv^{T}\Theta\overline{\rv} = \rho \sum_{i,j} \frac{\pd^2\rho}{\pd z_i\pd\bar{z}_j} v_i\overline{v_j}.
\end{equation*}
This completes the proof.
\end{proof}

\begin{lemma} \label{Lem:VBCurv}
Let $(\Omega,\omega)$ be a Hermitian manifold of dimension $n$. Let $E\to \Omega$ be a holomorphic vector bundle of rank $r$, endowed with a singular Hermitian metric $h$. Let $s=(s_1,\ldots,s_m)$ be a tuple of holomorphic functions on $\Omega$, where $1\leq m\leq n$. Let $k$ be a positive integer and $\rho=|s|^{2k}$. Let $f\in H^0(\Omega,K_\Omega\otimes E)$ and $\xi = \bar{\pd}(\rho f)$. Then
\begin{equation} \label{Eq:CurvPair}
	\inner{[\ddbar\rho\otimes\Id_E,\Lambda_\omega]^{-1}\xi,\xi}_{\omega,h} \leq \rho|f|_{\omega,h}^2
\end{equation}
at any point $x\in\Omega$ such that $h(x)$ is non-degenerate.
\end{lemma}

Recall that, when $[\ddbar\rho\otimes\Id_E,\Lambda_\omega]$ is degenerate, the left hand side of \eqref{Eq:CurvPair} is \textsc{defined} as the smallest number $C$ in $[0, +\infty]$ such that
\begin{equation*}
|\inner{\xi,g}_{\omega,h}|^2 \leq C \inner{[\ddbar\rho\otimes\Id_E,\Lambda_\omega]g,g}_{\omega,h}, \quad \forall g\in\wedge^{n,1}\Omega\otimes E.
\end{equation*}

\begin{proof}
Since the conclusion is a pointwise estimate, we only need to prove the inequality at a fixed point $x\in \Omega$ such that $h(x)$ is non-degenerate. We take a coordinate neighborhood $(U,z)$ of $x$ such that $z(x)=0$ and $\omega(x) = \sqrt{-1}\sum \dd z_i\wedge \dd\bar{z}_i$. We may further assume that $E|_U$ is trivial. Since $h(x)$ is non-degenerate, we take a holomorphic frame $(e_1,\ldots,e_r)$ of $E|_U$ which is orthonormal at $x$. We write
\[ f|_U = \sum_\alpha f_\alpha \dd z\otimes e_\alpha, \]
where $f_\alpha\in\calO(U)$ and $\dd z = \dd z_1 \wedge\cdots\wedge \dd z_n$. Then
\[ \xi = \bar{\pd}(\rho f) = \sum_\alpha (f_\alpha\bar{\pd}\rho) \wedge \dd z\otimes e_\alpha. \]
Let $g = \sum_\alpha g_\alpha \wedge \dd z\otimes e_\alpha$ be an arbitrary element of $(\wedge^{n,1}\Omega\otimes E)_x$, with $g_\alpha = \sum_i g_{i\alpha} \dd\bar{z}_i$. In the following, we perform all computations at the given point $x\in \Omega$.

By direct computation,
\begin{gather*}
	\inner{[\ddbar\rho\otimes\Id_E,\Lambda_\omega]g,g}_{\omega,h} = \sum_{i,j,\alpha} \frac{\pd^2\rho}{\pd z_i\pd\bar{z}_j} g_{i\alpha} \overline{g_{j\alpha}}.
\end{gather*}
For any positive numbers $\theta_\alpha$ ($1\leq\alpha\leq r$), it follows from the Cauchy--Schwarz inequality and Lemma \ref{Lem:Curv} that
\begin{align*}
	|\inner{\xi,g}_{\omega,h}|^2 & = \bigg| \sum_\alpha \inner{f_\alpha \bar{\pd}\rho, g_\alpha} \bigg|^2 \leq \sum_\alpha \frac{1}{\theta_\alpha} |\inner{f_\alpha \bar{\pd}\rho, g_\alpha}|^2 \cdot \sum_\alpha \theta_\alpha \\
	& \leq \sum_\alpha \frac{1}{\theta_\alpha} \rho|f_\alpha|^2 \left( \sum_{i,j} \frac{\pd^2\rho}{\pd z_i\pd\bar{z}_j} g_{i\alpha} \overline{g_{j\alpha}} \right) \cdot \sum_\alpha \theta_\alpha.
\end{align*}
Taking $\theta_\alpha = \rho|f_\alpha|^2 + \eps$ and letting $\eps\to0^+$, we obtain
\begin{align*}
	|\inner{\xi,g}_{\omega,h}|^2 & \leq \sum_\alpha \rho|f_\alpha|^2 \cdot \sum_\alpha \left( \sum_{i,j} \frac{\pd^2\rho}{\pd z_i\pd\bar{z}_j} g_{i\alpha} \overline{g_{j\alpha}} \right) \\
	& = \rho|f|_{\omega,h}^2 \inner{[\ddbar\rho\otimes\Id_E,\Lambda_\omega]g,g}_{\omega,h}.
\end{align*}
Since $g$ is arbitrary, this completes the proof.
\end{proof}

\section{A Monotone Result} \label{Sec:Mono}

In Berndtsson--Lempert's \cite{BL16} approach to optimal $L^2$ extension theorems, one needs to take a parametrized family of weights that vary in a plurisubharmonic way, and then use the positivity of the associated direct image (see \cite{Berndtsson09}) to obtain a monotone result. In our article, given a tuple $s=(s_1,\ldots,s_m)$ of holomorphic functions on $\Omega$, we will consider the following plurisubharmonic function on $\CC\times\Omega$ (with $\tau\in\CC$ as the parameter):
\[ e^{\operatorname{Re}\tau}|s|^{2k} = \exp(\operatorname{Re}\tau + \log|s|^{2k}). \]
Since we are dealing with singular Hermitian metrics, Berndtsson's theorem on the positivity of direct images is not available. In this section, we adapt the arguments of Li--Meng--Ning--Zhou \cite{LMNZ2} to prove the required result using the $L^2$-optimal condition and the curvature estimate obtained in Section \ref{Sec:Curv}.

We fix the setting of this section. Let $\Omega$ be a Stein manifold of dimension $n$, equipped with a K\"ahler metric $\omega$. Let $E\to \Omega$ be a trivial holomorphic vector bundle of rank $r\geq1$, endowed with an $L^2$-optimal singular Hermitian metric $h$ such that $h^*$ is upper semi-continuous. Let $\psi$ be a smooth strictly plurisubharmonic function on $\Omega$. Let $s=(s_1,\ldots,s_m)$ be a tuple of holomorphic functions on $\Omega$, where $1\leq m\leq n$. Assume that $S:=\{s=0\}\neq\emptyset$ and $\dd s_1\wedge\cdots\wedge \dd s_m\neq0$ on $S$. Assume that $|s|<1$ on $\Omega$, where $|s|^2=\sum_{\alpha=1}^m|s_\alpha|^2$.

For every positive integer $k$ and positive real $c$, we set
\begin{equation*}
	\Psi_{c,k} := \psi + c|s|^{2k}.
\end{equation*}
We consider the following spaces of $L^2$ holomorphic sections:
\begin{equation*}
	\calH_\psi := \left\{ f\in H^0(\Omega,K_\Omega\otimes E): \|f\|_\psi^2 = \int_\Omega |f|^2_{\omega,h}e^{-\psi} \dV_\omega < +\infty \right\}
\end{equation*}
and
\begin{equation*}
	\calH_{c,k} := \left\{ f\in H^0(\Omega,K_\Omega\otimes E): \|f\|_{c,k}^2 = \int_\Omega |f|^2_{\omega,h}e^{-\Psi_{c,k}} \dV_\omega < +\infty \right\}.
\end{equation*}
Recall that $\psi, \Psi_{c,k}$ and $\omega$ are continuous. By Lemma \ref{Lem:usc}, the metric $h$ is locally bounded from below by continuous Hermitian metrics. Then it is clear that $\calH_{c,k}$ and $\calH_\psi$ are Hilbert spaces. Moreover, since $|s|$ is bounded, $\calH_{c,k}$ equals $\calH_\psi$ as a vector space. We also denote by $\Inner{\cdot,\cdot}_{c,k}$ and $\Inner{\cdot,\cdot}_\psi$ the inner products of $\calH_{c,k}$ and $\calH_\psi$.

\begin{lemma}\label{Lem:Convex}
Let $\ell$ be a nonzero continuous linear functional on $\calH_\psi$. We regard $\ell$ as a functional acting on each $\calH_{c,k}$. Then the function
\begin{equation*}
	t \mapsto \log \|\ell\|_{e^t,k}^2
\end{equation*}
is convex on $\RR$.
\end{lemma}

\begin{proof}
Since $k$ is fixed throughout the proof, we omit the subscript $k$ in $\Inner{\cdot,\cdot}_{c,k}$ and $\|\cdot\|_{c,k}$. Let $\rho=|s|^{2k}$. Let
\begin{equation*}
	M(c) := \min\left\{ \|f\|_c^2: f\in \calH_{c,k}, \ell(f)=1 \right\}.
\end{equation*}
The set $\{f: \ell(f)=1\}$ is a nonempty closed affine hyperplane of $\calH_{c,k}$, so the minimum is attained at a unique point $f_c$. Since $\|\ell\|_c^2 = 1/M(c)$, it suffices to show that
\[ t\mapsto\log M(e^t) \]
is concave on $\RR$. 

We first show that the map $c\in\RR_+ \mapsto f_c\in \calH_\psi$ is smooth, so that $M(c)$ is a smooth function on $(0,+\infty)$. Given $a>0$, we consider the Hilbert space
\[ \calL_a = L^2(\Omega,K_\Omega\otimes E; \omega,h,\Psi_{a,k}). \]
Then $\calH_a$ is a closed subspace of $\calL_a$. Let $P_a:\calL_a\to\calH_a$ be the orthogonal projection. Following Berndtsson's idea, we define a smooth map
\[ \Gamma: \RR_+\times\calH_\psi \to \calH_\psi, \quad (c,f)\mapsto P_a\big(e^{(a-c)\rho}f\big)-f_a. \]
Since $\Gamma(a,f)=f-f_a$ for any $f\in\calH_\psi$, the partial derivative $D_2\Gamma(a,f_a): \calH_\psi\to\calH_\psi$ is the identity map. By the implicit function theorem for Banach spaces (see \cite[pp. 16--21]{GTM191}), there exist a neighborhood $I$ of $a$ and a smooth map $\gamma: I\to\calH_\psi$ such that $\gamma(a)=f_a$ and $\Gamma(c,\gamma(c))=0$ ($\forall c\in I$). We write $\tilde{f}_c$ for $\gamma(c)$. For any $g\in\ker\ell$, we have
\begin{align*}
\Inner{\tilde{f}_c,g}_c & = \Inner{e^{(a-c)\rho}\tilde{f}_c,g}_a = \Inner{P_a\big(e^{(a-c)\rho}\tilde{f}_c\big),g}_a \\
& = \Inner{P_a\big(e^{(a-c)\rho}\tilde{f}_c\big)-f_a,g}_a = \Inner{\Gamma(c,\tilde{f}_c),g}_a = 0,
\end{align*}
where in the third equality we use the fact that $f_a\perp\ker\ell$ in $\calH_a$. Therefore, $\tilde{f}_c\perp\ker\ell$ in $\calH_c$. Since $\tilde{f}_c\neq0$ (otherwise $f_a=0$), we know $f_c = \tilde{f}_c/\ell(\tilde{f}_c)$. Then the smoothness of $c\mapsto\tilde{f}_c$ implies the smoothness of $c\mapsto f_c$ on $I\ni a$.

For convenience, we write
\[ f'_c := \frac{\dd}{\dd c}(f_c) = \lim_{\Delta c\to0} \frac{f_{c+\Delta c}-f_c}{\Delta c} \in \calH_\psi. \]
Since $\ell(f_c) \equiv 1$, differentiating in $c$ yields $\ell(f'_c)=0$, hence $f'_c\in\ker\ell$.

Since $f_c$ is the minimizer for $M(c)$, it is clear that $f_c\perp \ker\ell$ in $\calH_{c,k}$. In particular, $\Inner{f_c,f'_c}_c = 0$. For any $g\in\ker\ell$, we have
\begin{equation*}
	\Inner{f_c,g}_c = \int_\Omega \inner{f_c,g}_{\omega,h} e^{-\psi-c\rho} \dV_\omega = 0.
\end{equation*}
Differentiating in $c$ yields
\begin{equation*}
	\int_\Omega \inner{f'_c,g}_{\omega,h} e^{-\psi-c\rho} \dV_\omega - \int_\Omega  \inner{\rho f_c,g}_{\omega,h}  e^{-\psi-c\rho} \dV_\omega = 0.
\end{equation*}
Hence,
\begin{equation} \label{Eq:FirstVariation}
	\Inner{\rho f_c,g}_c = \Inner{f'_c,g}_c, \quad \forall g\in\ker\ell.
\end{equation}
In particular, with $g=f'_c$, we have
\begin{equation} \label{Eq:VariationNorm}
	\Inner{\rho f_c,f'_c}_c = \|f'_c\|^2_c.
\end{equation}

First we compute the derivatives of
\begin{equation*}
	M(c) = \|f_c\|^2_c = \int_\Omega \inner{f_c,f_c}_{\omega,h} e^{-\psi-c\rho} \dV_\omega.
\end{equation*}
Differentiating in $c$ yields
\begin{align*} 
	M'(c) = &\, \int_\Omega \inner{f'_c,f_c}_{\omega,h} e^{-\psi-c\rho} \dV_\omega + \int_\Omega \inner{f_c,f'_c}_{\omega,h} e^{-\psi-c\rho} \dV_\omega \\ & - \int_\Omega \inner{\rho f_c,f_c}_{\omega,h} e^{-\psi-c\rho} \dV_\omega.
\end{align*}
As $\Inner{f_c,f'_c}_c = 0$, we get
\begin{equation} \label{Eq:M'}
	M'(c) = - \int_\Omega \inner{\rho f_c,f_c}_{\omega,h} e^{-\psi-c\rho} \dV_\omega = -\Inner{\rho f_c,f_c}_c.
\end{equation}
Differentiating in $c$ once again yields
\begin{align*}
	M''(c) = &\, - \int_\Omega \inner{\rho f'_c,f_c}_{\omega,h} e^{-\Psi_{c,k}} \dV_\omega - \int_\Omega \inner{\rho f_c,f'_c}_{\omega,h} e^{-\Psi_{c,k}} \dV_\omega \\
	& + \int_\Omega \inner{\rho f_c,\rho f_c}_{\omega,h} e^{-\Psi_{c,k}} \dV_\omega \\
	= &\, - \Inner{f'_c,\rho f_c}_c - \Inner{\rho f_c,f'_c}_c + \|\rho f_c\|_c^2.
\end{align*}
Using equation \eqref{Eq:VariationNorm} and its complex conjugate, we get
\begin{equation*}
	M''(c) = \|\rho f_c\|_c^2 - 2\|f'_c\|_c^2.
\end{equation*}

Next we consider the orthogonal decomposition of $\rho f_c \in L^2(\Omega, K_\Omega\otimes E; \omega,h,\Psi_{c,k})$:
\[ \rho f_c = v_c + u_c, \quad v_c\in \calH_{c,k}, \quad u_c \in L^2(\Omega, K_\Omega\otimes E; \omega,h,\Psi_{c,k}) \ominus \calH_{c,k}. \]
Recall that
\[ \calH_{c,k} = \ker\ell \oplus \operatorname{Span}(f_c), \]
since $f_c\perp\ker\ell$ and $\ell(f_c)=1$.
For any $g\in\ker\ell$, it follows from \eqref{Eq:FirstVariation} that
\[ \Inner{v_c,g}_c = \Inner{\rho f_c,g}_c = \Inner{f'_c,g}_c. \]
Therefore, the orthogonal projection of $v_c$ onto $\ker\ell$ is precisely $f'_c$.
Moreover,
\[ \Inner{v_c,f_c}_c = \Inner{\rho f_c,f_c}_c = -M'(c). \]
As $\|f_c\|_c^2 = M(c)$, we obtain the orthogonal decomposition
\[ v_c = f'_c - \frac{M'(c)}{M(c)}f_c \in \ker\ell \oplus \operatorname{Span}(f_c). \]

Since the above decomposition is orthogonal,
\[ \big\| \rho f_c \big\|_c^2 = \|v_c\|_c^2 + \|u_c\|_c^2 = \| f'_c\|_c^2 + \frac{M'(c)^2}{M(c)} + \|u_c\|_c^2. \]
Consequently,
\begin{equation} \label{Eq:M''}
	M''(c) = \frac{M'(c)^2}{M(c)} + \|u_c\|_c^2 - \|f_c'\|_c^2.
\end{equation}

Finally we compute the derivatives of $\log M(e^t)$:
\begin{gather*}
	\frac{\dd}{\dd t} \Big(\log M(e^t)\Big) = e^t\frac{M'(e^t)}{M(e^t)}, \\
	\frac{\dd^2}{\dd t^2} \Big(\log M(e^t)\Big) = e^t\frac{M'(e^t)}{M(e^t)} + e^{2t}\frac{M''(e^t)}{M(e^t)} - e^{2t}\left(\frac{M'(e^t)}{M(e^t)}\right)^2.
\end{gather*}
Writing $c=e^t$ and using \eqref{Eq:M''}, we have
\begin{align*}
	\frac{\dd^2}{\dd t^2} \Big(\log M(e^t)\Big) & = c\frac{M'(c)}{M(c)} + c^2\frac{M''(c)}{M(c)} - c^2\left(\frac{M'(c)}{M(c)}\right)^2 \\
	& = \frac{c^2}{M(c)} \left( \frac{1}{c}M'(c) +  \|u_c\|_c^2 - \|f_c'\|_c^2 \right).
\end{align*}

It remains to estimate $\|u_c\|_c^2$. Recall that $\rho f_c - u_c$ is holomorphic and $u_c$ is perpendicular to $\calH_{c,k}$. Therefore, $u_c$ is precisely the minimal solution of
\[ \bar{\pd}u = \xi  := \bar{\pd}(\rho f_c) = \bar{\pd}\rho \wedge f_c \]
in $L^2(\Omega,K_\Omega\otimes E; \omega,h,\Psi_{c,k})$. Recall that $\Omega$ is Stein, $\omega$ is K\"ahler, $E\to \Omega$ is trivial, and $\Psi_{c,k}=\psi+c\rho$ is smooth strictly plurisubharmonic. Since $h$ is $L^2$-optimal in the sense of Definition \ref{Def:L2Opt}, we have
\begin{equation*}
   \int_\Omega |u_c|_{\omega,h}^2 e^{-\Psi_{c,k}} \dV_\omega \leq \int_\Omega \inner{[\ddbar\Psi_{c,k}\otimes\Id_E,\Lambda_\omega]^{-1}\xi,\xi}_{\omega,h} e^{-\Psi_{c,k}} \dV_\omega.
\end{equation*}
For almost every $x\in\Omega$, the Hermitian form $h(x)$ is non-degenerate. For such a point, it follows from the inequality $\ddbar\Psi_{c,k}\geq c\ddbar\rho$ and Lemma \ref{Lem:VBCurv} that
\begin{equation*}
\inner{[\ddbar\Psi_{c,k}\otimes\Id_E, \Lambda_\omega]^{-1} \xi,\xi}_{\omega,h} \leq \frac{1}{c} \inner{[\ddbar\rho\otimes\Id_E, \Lambda_\omega]^{-1} \xi,\xi}_{\omega,h} \leq \frac{1}{c} \rho|f_c|_{\omega,h}^2.
\end{equation*}
Therefore,
\begin{equation*}
    \int_\Omega |u_c|_{\omega,h}^2 e^{-\Psi_{c,k}} \dV_\omega \leq \frac{1}{c} \int_\Omega \rho|f_c|_{\omega,h}^2 e^{-\Psi_{c,k}} \dV_\omega.
\end{equation*}

Together with \eqref{Eq:M'}, this gives
\begin{equation*}
	\|u_c\|_c^2 \leqslant  -\frac{1}{c} M'(c).
\end{equation*}
As a consequence,
\begin{equation*}
	\frac{\dd^2}{\dd t^2} \Big(\log M(e^t)\Big) \leqslant -\frac{c^2}{M(c)}\|f_c'\|_c^2 \leqslant 0.
\end{equation*}
This completes the proof.
\end{proof}

\begin{remark}
Following \cite{LMNZ2}, we present an alternative proof of the smoothness of $c\mapsto f_c$. Let $\calL_\psi = L^2(\Omega,K_\Omega\otimes E;\omega,h,\psi)$. We denote by $\|\cdot\|_\psi$ and $\Inner{\cdot,\cdot}_\psi$ its norm and inner product. Clearly, $\calH_\psi$ is a closed subspace of $\calL_\psi$. We denote by $P$ the orthogonal projection from $\calL_\psi$ to $\calH_\psi$. Then
\[ \Inner{u,v}_c = \Inner{e^{-c\rho}u,v}_\psi = \Inner{P(e^{-c\rho}u),v}_\psi, \quad \forall u,v\in\calH_\psi. \]
We consider the bounded linear operator
\[ T_c:\calH_\psi\to\calH_\psi, \quad u\mapsto P(e^{-c\rho}u). \]
Since $0\leq\rho\leq1$, it is clear that $e^{-c}\Id\leq T_c\leq \Id$. In particular, $T_c$ is invertible. Since $c\mapsto e^{-c\rho}$ is smooth, it is routine to show that $c\mapsto T_c$ is smooth. Then $c\mapsto T_c^{-1}$ is also smooth.

Let $f_0\in\calH_\psi$ satisfy $\ell(f_0)=1$ and minimize $\|f_0\|_\psi$. Then
\[ \Inner{f_0,g}_\psi = 0, \quad \forall g\in\ker\ell. \]
We define $\widetilde{f}_c = T_c^{-1}(f_0)$. Then
\[ \Inner{\widetilde{f}_c,g}_c = \Inner{T_c(\widetilde{f}_c),g}_\psi = \Inner{f_0,g}_\psi = 0, \quad \forall g\in\ker\ell. \]
Therefore, $\widetilde{f}_c \perp \ker\ell$ in $\calH_{c,k}$ and we conclude that $f_c = \widetilde{f}_c / \ell(\widetilde{f}_c)$. Now the smoothness of $c\mapsto T_c^{-1}$ implies the smoothness of $c\mapsto f_c$.
\end{remark}

We also need to estimate the norm $\|\ell\|_{c,k}$ for linear functionals $\ell$ of a particular form.

\begin{lemma} \label{Lem:ell}
Let $\ell$ be a linear functional on $\calH_\psi$ of the form
\begin{equation} \label{Eq:ellDef}
	\ell=\sum_{j=1}^N \beta_j: \quad g \in \calH_\psi \mapsto \sum_{j=1}^N \inner{\beta_j, g(x_j)} \in \CC,
\end{equation}
where $\inner{\cdot,\cdot}$ denotes the pairing and
\begin{equation*}
	N\geq1, \quad x_j\in S, \quad \beta_j\in (K_\Omega\otimes E)_{x_j}^*.
\end{equation*}
Then $\ell$ is continuous and there exist positive constants $c_0$ and $M$ (depending on $k$ and $\ell$) such that
\begin{equation*}
	\|\ell\|_{c,k}^2 \leq Mc^{m/k}, \quad \forall c>c_0.
\end{equation*}
\end{lemma}

\begin{proof}
Since
\begin{align*}
	|\ell(g)|^2 = \left| \sum_{j=1}^N \inner{\beta_j, g(x_j)} \right|^2 & \leq N \sum_{j=1}^N |\inner{\beta_j, g(x_j)}|^2,
\end{align*}
it is sufficient to prove the lemma in the case that $\ell = \beta \in (K_\Omega\otimes E)_x^*$ has only one term.

Let $x\in S$ be fixed. Recall that $\dd s_1\wedge\cdots\wedge \dd s_m\neq0$ on $S=\{s=0\}$. We may take a coordinate neighborhood $(W,z)$ of $x$ such that $z_i=s_i$ ($1\leq i\leq m$). We may further assume that $z(x)=0$, $U = \BB_\eps^m\times\BB_\eps^{n-m} \Subset W$, and $E|_W$ is trivial. Let $z'=(z_1,\ldots,z_m)$, $z''=(z_{m+1},\ldots,z_n)$, and $\dd z = \dd z_1\wedge\cdots\wedge \dd z_n$. We take a holomorphic frame $(e_1,\ldots,e_r)$ of $E|_W$. By Lemma \ref{Lem:usc}, $h$ is locally bounded from below by continuous Hermitian metrics. Since $U$ is relatively compact, there exists a constant $C_1>1$ such that
\[ |v|_{\omega,h}^2 \geq \frac{1}{C_1} \sum_\alpha|v_\alpha|^2  \]
for any
\[ v = \sum_\alpha v_\alpha \dd z\otimes e_\alpha \in (K_\Omega\otimes E)|_U. \]
There exists another constant $C_2>1$ such that
\[ \dV_\omega \geq \frac{1}{C_2} \dd\lambda \]
on $U$, where $\dd\lambda$ is the Lebesgue measure in the coordinates $z$.

For $g\in\calH_\psi$, we write $g|_U = \sum_\alpha g_\alpha \dd z\otimes e_\alpha$, where $g_\alpha \in \calO(U)$. Since $\psi$ is locally bounded above,
\begin{equation*}
\|g\|_{c,k}^2 \geq \int_U |g|_{\omega,h}^2 e^{-\psi-c|s|^{2k}} \dV_\omega \geq \frac{1}{C_1C_2 \exp(\sup_U\psi)} \sum_\alpha \int_U |g_\alpha|^2 e^{-c|z'|^{2k}} \dd\lambda.
\end{equation*}
Since $z''\mapsto|g_\alpha(z',z'')|^2$ is plurisubharmonic, Fubini's theorem and the mean value inequality imply
\begin{equation*}
\int_U |g_\alpha|^2e^{-c|z'|^{2k}} \dd\lambda \geq \Vol(\BB_\eps^{n-m}) \int_{\BB_\eps^m} |g_\alpha(z',0)|^2 e^{-c|z'|^{2k}} \dd\lambda.
\end{equation*}
Since $z'\mapsto|g_\alpha(z',0)|^2$ is plurisubharmonic and the weight $e^{-c|z'|^{2k}}$ is radially symmetric, writing the integral in polar coordinates and using the mean value inequality yields
\begin{equation*}
\int_{\BB_\eps^m} |g_\alpha(z',0)|^2 e^{-c|z'|^{2k}} \dd\lambda \geq |g_\alpha(0,0)|^2 \int_{\BB_\eps^m} e^{-c|z'|^{2k}} \dd\lambda.
\end{equation*}
Since $\beta \in (K_\Omega\otimes E)_x^*$, using a local trivialization, there exists a constant $C_3>0$ such that
\[ |\inner{\beta,g(x)}|^2 \leq C_3\sum_\alpha |g_\alpha(0,0)|^2. \]
In summary,
\begin{equation*}
\|g\|_{c,k}^2 \geq \frac{\Vol(\BB_\eps^{n-m})}{C_1C_2C_3 \exp(\sup_U\psi)} |\inner{\beta, g(x)}|^2 \int_{\BB_\eps^m} e^{-c|z'|^{2k}} \dd\lambda.
\end{equation*}
Since the last integral is positive, this proves the continuity of $\ell:\calH_\psi\to\CC$.

It remains to estimate the last integral,
\begin{align*}
	\int_{\BB_\eps^m} e^{-c|z'|^{2k}} \dd\lambda & = \frac{2\pi^m}{(m-1)!} \int_0^\eps e^{-ct^{2k}}t^{2m-1} \dd t \\
	& = \frac{\pi^m}{k(m-1)!\,c^{m/k}} \int_0^{c\eps^{2k}} e^{-\tau}\tau^{m/k-1} \dd\tau.
\end{align*}
Since
\begin{equation*}
	\lim_{c\to+\infty} \int_0^{c\eps^{2k}} e^{-\tau}\tau^{m/k-1} \dd\tau = \int_0^{+\infty} e^{-\tau}\tau^{m/k-1} \dd\tau = \Gamma\left(\frac{m}{k}\right),
\end{equation*}
there exists $c_0>1$ such that
\begin{equation*}
	\int_0^{c_0\eps^{2k}} e^{-\tau}\tau^{m/k-1} \dd\tau \geq \frac{1}{2} \Gamma\left(\frac{m}{k}\right).
\end{equation*}
In conclusion, there is a constant $\delta>0$ such that
\begin{equation*}
	\|g\|_{c,k}^2 \geq \delta c^{-m/k} |\inner{\beta,g(x)}|^2, \quad \forall g\in\calH_\psi, \forall c>c_0.
\end{equation*}
This completes the proof.
\end{proof}

Combining Lemma \ref{Lem:Convex} and Lemma \ref{Lem:ell}, we obtain the following monotone result, which plays an important role in our proof of Theorem \ref{Thm:GrifPos} and Theorem \ref{Thm:OptExt}.

\begin{lemma} \label{Lem:Monotone}
Let $\ell$ be a linear functional on $\calH_\psi$ defined by \eqref{Eq:ellDef}. For any $0<c_0<c$, we have
\begin{equation*}
	c_0^{-m/k} \|\ell\|_{c_0,k}^2 \geq c^{-m/k} \|\ell\|_{c,k}^2.
\end{equation*}
\end{lemma}

\begin{proof}
By Lemma \ref{Lem:Convex},
\[ t \mapsto \log\|\ell\|_{e^t,k}^2 \]
is convex on $\RR$. By Lemma \ref{Lem:ell}, there exists a constant $M>1$ such that
\[ \|\ell\|_{c,k}^2 \leq Mc^{m/k}, \quad c\gg1. \]
It follows that
\[ t \mapsto \log\|\ell\|_{e^t,k}^2 - \frac{m}{k}t \]
is a convex function on $\RR$ which is bounded above near $+\infty$. Consequently, the function is non-increasing. Therefore, for any $0<c_0<c$, we have
\[ \log\|\ell\|_{c_0,k}^2 - \frac{m}{k}\log c_0 \geq \log\|\ell\|_{c,k}^2 - \frac{m}{k}\log c, \]
Taking the exponential of both sides, we complete the proof.
\end{proof}

\section{Holomorphic Ellipsoids and Lebesgue Points}\label{Sec:HELP}

To prove the Griffiths semi-positivity of a singular Hermitian metric, we need to test the plurisubharmonicity of certain functions. First, we recall a characterization of plurisubharmonic functions via mean-value inequalities on holomorphic ellipsoids.

Following \cite{LiXuZhou}, we call a domain $Q$ in $\CC^n$ a \textit{holomorphic ellipsoid} if it can be written as
$$ Q = \{z\in\CC^n: a_1^2|w_1|^2+\cdots+a_n^2|w_n|^2<1\}, $$
where $w=\mathrm{U}z$ is a unitary change of coordinates and $a_j>0$ are constants. They are smooth counterparts of \textit{holomorphic cylinders} considered by Deng--Ning--Wang--Zhou \cite{DNWZ23}. Let $\psi$ be an upper semi-continuous function on a domain $\Omega\subset\CC^n$. Then $\psi$ is plurisubharmonic if and only if for any $x\in\Omega$ and any holomorphic ellipsoid $Q$ with $x+Q\Subset\Omega$, the following mean-value inequality holds:
\begin{equation*}
	\psi(x) \leq \frac{1}{\Vol(Q)} \int_{x+Q} \psi \dd\lambda.
\end{equation*}
For our purposes, we only require the mean-value inequality to hold almost everywhere.

\begin{lemma}[{\cite[Lemma 5.1]{LiXuZhou}}] \label{Lem:aePSH}
Let $\psi$ be an upper semi-continuous function on $\Omega\subset\CC^n$ such that $\psi>-\infty$ almost everywhere. Assume that there exists a set $S\subset\Omega$ of measure zero such that
$$ \psi(x) \leq \frac{1}{\Vol(Q)} \int_{x+Q} \psi \dd\lambda $$
for any $x\in\Omega\setminus S$ and any holomorphic ellipsoid $Q$ with $x+Q\Subset\Omega$. Then there exists a plurisubharmonic function $\widetilde{\psi}$ on $\Omega$ such that $\psi=\widetilde{\psi}$ on $\Omega\setminus S$. In particular, if $\psi$ is strongly upper semi-continuous, then $\psi$ is plurisubharmonic on $\Omega$.
\end{lemma}

\begin{remark}
If the function $\psi$ in Lemma \ref{Lem:aePSH} is merely assumed to be locally integrable, one can still show that the standard convolution $\psi_\eps$ is plurisubharmonic and decreases to a plurisubharmonic function $\hat\psi$ as $\eps\searrow0$. Moreover, $\psi_\eps$ converges to $\psi$ almost everywhere. Hence, $\psi$ is equal almost everywhere to a plurisubharmonic function.
\end{remark}

Next, we prove a convergence result for Lebesgue points that will be used later.

Let $f$ be a locally integrable function on $\RR^N$. Recall that a \textit{Lebesgue point} $x_0$ for $f$ is a point where
$$ \lim_{\eps\to0} \frac{1}{\eps^N} \int_{\{|x-x_0|<\eps\}}|f(x)-f(x_0)| \dd\lambda = 0. $$
It is well-known that almost every $x_0\in\RR^N$ is a Lebesgue point for $f\in L_\loc^1(\RR^N)$.

\begin{lemma} \label{Lem:LebPtConv}
Let $Q = \{ a_1^2|z_1|^2 + \cdots + a_n^2|z_n|^2 < 1\}$ be an ellipsoid in $\CC^n$, where $a_j>0$ are constants. Let $s=(a_1z_1,\cdots,a_nz_n)$ be a tuple of holomorphic functions and $k$ a positive integer. Assume that $0$ is a Lebesgue point of $\rho\in L^1(Q)$. Then
\begin{equation*}
\lim_{c\to+\infty} c^{n/k} \int_Q \rho e^{-c|s|^{2k}} \dd\lambda = \Gamma\left(1+\frac{n}{k}\right) \Vol(Q) \rho(0).
\end{equation*}
\end{lemma}

\begin{proof}
Making the change of variables $w_j=a_jz_j$, we obtain
\begin{equation*}
	c^{n/k} \int_Q \rho e^{-c|s|^{2k}} \dd\lambda = \frac{c^{n/k}}{a_1^2\cdots a_n^2} \int_{\BB^n} \tilde{\rho}(w) e^{-c|w|^{2k}} \dd\lambda_w,
\end{equation*}
where $\tilde{\rho}(w)=\rho(w_1/a_1,\ldots,w_n/a_n)$. By polar coordinates,
\begin{equation*}
	\int_{\BB^n} e^{-c|w|^{2k}} \dd\lambda_w = \frac{2\pi^n}{(n-1)!} \int_0^1 e^{-ct^{2k}}t^{2n-1} \dd t = \frac{n}{k c^{n/k}} \frac{\pi^n}{n!} \int_0^c e^{-\tau}\tau^{n/k-1} \dd\tau.
\end{equation*}
Since $\Vol(Q) = \pi^n/(n!\,a_1^2\cdots a_n^2)$, it follows that
\begin{multline*}
	\frac{c^{n/k}}{a_1^2\cdots a_n^2} \int_{\BB^n} \rho(0) e^{-c|w|^{2k}} \dd\lambda_w
	= \frac{n}{k} \Vol(Q) \rho(0) \int_0^c e^{-\tau}\tau^{n/k-1} \dd\tau \\
	\to \Gamma\left(1+\frac{n}{k}\right) \Vol(Q)\rho(0), \quad \text{as } c\to+\infty.
\end{multline*}
Then it is sufficient to show that
\begin{equation} \label{Eq:LimDiff}
	\lim_{c\to+\infty} \frac{c^{n/k}}{a_1^2\cdots a_n^2} \int_{\BB^n} |\tilde{\rho}(w)-\rho(0)| e^{-c|w|^{2k}} \dd\lambda_w = 0.
\end{equation}

We set $\eta(w) := |\tilde{\rho}(w)-\rho(0)|$. Since the ellipsoids $\{|s|<r\}=rQ$ are comparable to Euclidean balls, $0$ is still a Lebesgue point of $\eta\in L^1(\BB^n)$; that is,
\begin{equation*}
	\lim_{r\to0} \frac{1}{r^{2n}} \int_{\{|w|<r\}} \eta(w) \dd\lambda_w = 0.
\end{equation*}
Given $\eps>0$, there exists $\delta\in(0,1)$ such that
\begin{equation} \label{Eq:EtaSmall}
	\int_{\{|w|<r\}} \eta(w) \dd\lambda_w \leq \eps r^{2n}, \quad \forall\, 0<r\leq\delta.
\end{equation}
For convenience, set $\sigma(r) = r^{2n-1}\int_{\Sp^{2n-1}} \eta(rw) \dd S_w$ for $0<r<\delta$, and set $\sigma(r)=0$ for $r\geq\delta$. By Tonelli's theorem and the estimate \eqref{Eq:EtaSmall},
\begin{align*}
	\int_{\{|w|<\delta\}} & \eta(w) e^{-c|w|^{2k}} \dd\lambda_w
	= \int_0^{+\infty} \sigma(r) e^{-cr^{2k}} \dd r = \int_0^{+\infty} \sigma(r) \left( \int_0^{\exp(-cr^{2k})} \dd t \right) \dd r \\
	& = \int_0^1 \left( \int_0^{(\frac{1}{c}\ln\frac{1}{t})^{1/2k}} \sigma(r) \dd r \right) \dd t = \int_0^1 \left( \int_{\{|w|<\min\{\delta,(\frac{1}{c}\ln\frac{1}{t})^{1/2k}\}\}} \eta(w) \dd\lambda_w \right) \dd t \\
	& \leq \int_0^1 \eps\left(\frac{1}{c}\ln\frac{1}{t}\right)^{n/k} \dd t = \int_0^{+\infty} \eps c^{-n/k} e^{-\tau} \tau^{n/k} \dd\tau = \eps c^{-n/k} \Gamma\left(1+\frac{n}{k}\right).
\end{align*}
On the other hand,
\begin{equation*}
	\frac{c^{n/k}}{a_1^2\cdots a_n^2} \int_{\{\delta\leq|w|\leq1\}} \eta(w) e^{-c|w|^{2k}} \dd\lambda_w \leq \frac{c^{n/k}e^{-c\delta^{2k}}}{a_1^2\cdots a_n^2} \int_{\{\delta\leq|w|\leq1\}} \eta(w) \dd\lambda_w.
\end{equation*}
Since $\eta\in L^1(\BB^n)$ and $c^{n/k}e^{-c\delta^{2k}}\to0$ as $c\to+\infty$, the left-hand side tends to zero as $c\to+\infty$. Combining these estimates, we obtain
\begin{equation*}
	\varlimsup_{c\to+\infty} \frac{c^{n/k}}{a_1^2\cdots a_n^2} \int_{\BB^n} \eta(w) e^{-c|w|^{2k}} \dd\lambda_w \leq \frac{\eps}{a_1^2\cdots a_n^2} \Gamma\left(1+\frac{n}{k}\right).
\end{equation*}
Since $\eps>0$ is arbitrary, this proves \eqref{Eq:LimDiff}.
\end{proof}

\section{Griffiths Semi-positivity} \label{Sec:Proof1}

In this section, we prove Theorem \ref{Thm:GrifPos} in three steps. First, we study the local integrability of $h$. Then, we use the approach of Berndtsson--Lempert \cite{BL16} to prove an optimal $L^2$ extension result on suitable holomorphic ellipsoids. Finally, we apply the method of Deng--Ning--Wang--Zhou \cite{DNWZ23} to prove the Griffiths semi-positivity.

Since "$L^2$-optimal" and "Griffiths semi-positive" are local properties, we may simply assume that $X=\Omega$ is a domain in $\CC^n$ and $E=\underline{\CC^r}$ is a trivial holomorphic vector bundle of rank $r$.\\

\textbf{Step 1. Local integrability of $h$.}

By Lemma \ref{Lem:Coherent}, the multiplier submodule sheaf $\calE(h)$ of $(E,h)$ is coherent. Then
\[ Z := \supp \big(\calO(E)/\calE(h)\big) \]
is an analytic subset of $\Omega$. By assumption, $Z\neq\Omega$.

Let $(e_1,\ldots,e_r)$ be the standard frame of $E=\underline{\CC^r}$, and write $h_{ij}=\inner{e_i,e_j}_h$. Fix $1\leq i,j\leq r$ for the moment. Since $\calE(h)_x=\calO(E)_x$ for any $x\in\Omega\setminus Z$, the functions
\begin{equation} \label{Eq:Polarization}
|e_i+\sqrt{-1}^ke_j|_h^2 \quad (k=0,1,2,3)
\end{equation}
are locally integrable on $\Omega\setminus Z$. In particular, they are finite-valued almost everywhere. Recall that on each fiber $E_x$, the vectors with finite length form a linear subspace of $E_x$. When $|e_i|_h<+\infty$ and $|e_j|_h<+\infty$, we have the polarization identity
\begin{equation*}
h_{ij} := \inner{e_i,e_j}_h = \frac{1}{4} \sum_{k=0}^3 \sqrt{-1}^k |e_i+\sqrt{-1}^ke_j|_h^2.
 \end{equation*}
When $|e_i|_h=+\infty$ or $|e_j|_h=+\infty$, by a linear combination argument, at least three functions in \eqref{Eq:Polarization} take infinite value. This happens only on a set of zero measure. Therefore, $h_{ij}$ is almost everywhere equal to a locally integrable function on $\Omega\setminus Z$.

In conclusion, $h_{ij}\in L_\loc^1(\Omega\setminus Z)$ for all $1\leq i,j\leq r$. For convenience, we denote
\begin{equation*}
Y = \{ y\in\Omega\setminus Z: y \text{ is NOT a Lebesgue point for some } h_{ij} ~ (1\leq i,j\leq r) \}.
\end{equation*}
Clearly, $Y$ is a set of zero measure.\\

\textbf{Step 2. An optimal $L^2$ extension property.}

In this step, we fix a point $x\in \Omega\setminus(Y\cup Z)$ and a holomorphic ellipsoid $Q$ with $x+Q\Subset\Omega\setminus Z$. We claim that for any vector $v\in E_x$ with $|v|_h=1$, there exists a holomorphic section $F\in H^0(x+Q,E)$ such that $F(x)=v$ and
\begin{equation*}
    \int_{x+Q} |F|_h^2 \dd\lambda \leq \Vol(Q).
\end{equation*}

Without loss of generality, we may assume that $x=0$ and
\[ Q = \{ a_1^2|w_1|^2 + \cdots + a_n^2|w_n|^2 < 1 \}, \]
where $w=\mathrm{U}z$ is a unitary change of coordinates and $a_j>0$ are constants. We take a tuple of holomorphic functions $s=(a_1w_1,\cdots,a_nw_n)$ on $\CC^n$. Then $x+Q=\{|s|<1\}$ and $\{s=0\}=\{x\}$. We take a bounded smooth strictly plurisubharmonic function $\psi$ on $x+Q$ with $\psi(x)=0$. For every positive integer $k$ and positive real $c$, we set
\begin{equation*}
	\Psi_{c,k} = \psi + c|s|^{2k}.
\end{equation*}
We consider the following Hilbert spaces of holomorphic sections as in Section \ref{Sec:Mono},
\begin{equation*}
	\calH_\psi := \left\{ f\in H^0(x+Q,E): \|f\|_\psi^2 = \int_{x+Q} |f|_h^2 e^{-\psi} \dd\lambda < +\infty \right\}
\end{equation*}
and
\begin{equation*}
	\calH_{c,k} := \left\{ f\in H^0(x+Q,E): \|f\|_{c,k}^2 = \int_{x+Q} |f|_h^2 e^{-\Psi_{c,k}} \dd\lambda < +\infty \right\}.
\end{equation*}
Since $\Omega$ is a domain in $\CC^n$, we always identify $E$ with $K_\Omega\otimes E$, and take the standard K\"ahler metric $\omega=\ddbar|z|^2$ on $\CC^n$. Since $|s|$ is bounded, $\calH_{c,k}$ equals $\calH_\psi$ as a vector space. We also denote by $\Inner{\cdot,\cdot}_{c,k}$ and $\Inner{\cdot,\cdot}_\psi$ the inner products of $\calH_{c,k}$ and $\calH_\psi$.

We consider continuous linear functionals on $\calH_\psi$ of the form
\begin{equation} \label{Eq:ellPt}
	\ell: g \in \calH_\psi \mapsto \inner{\beta,g(x)} \in \CC,
\end{equation}
where $\beta\in E_x^*$. By Lemma \ref{Lem:Monotone}, for any $0<c_0<c$, we have
\begin{equation} \label{Eq:MonoPt}
	c_0^{-n/k} \|\ell\|_{c_0,k}^2 \geq c^{-n/k} \|\ell\|_{c,k}^2.
\end{equation}

Writing $v=\sum v_ie_i(x) \in E_x$, we consider the constant extension
\[ \tilde{F} = \sum v_ie_i \in H^0(x+Q,E). \]
Since $h_{ij}\in L_\loc^1(\Omega\setminus Z)$ and $x+Q \Subset \Omega\setminus Z$, it is clear that
\[ \int_{x+Q}|\tilde{F}|_h^2\dd\lambda < +\infty. \]
Then $\tilde{F}\in\calH_{c,k}$. We define
\[ \calI := \{g\in \calH_\psi: g(x)=0\}, \]
which is a closed subspace of $\calH_{c,k}$. We denote by $F_{c,k}$ the orthogonal projection of $\tilde{F}$ onto $\calH_{c,k} \ominus \calI$. Then $F_{c,k}$ is the minimal $L^2$ extension of $v$ in $\calH_{c,k}$.

For the continuous linear functional $\ell$ of the form \eqref{Eq:ellPt}, it is clear that $\ell$ vanishes on $\calI$. Moreover, if $g\in\calH_{c,k}$ satisfies $\ell(g)=0$ for all such $\ell$, then $g\in\calI$. Therefore, the Riesz representatives of such $\ell$ in $\calH_{c,k}$ constitute a dense subset of $\calH_{c,k} \ominus \calI$. As a consequence,
\begin{equation*}
	\|F_{c,k}\|_{c,k}^2 = \sup_\ell \frac{|\ell(\tilde{F})|^2}{\|\ell\|_{c,k}^2}.
\end{equation*}
Combining this with the inequality \eqref{Eq:MonoPt}, for any $0<c_0<c$, we have
\begin{equation*}
	c_0^{n/k}\|F_{c_0,k}\|_{c_0,k}^2 = \sup_\ell \frac{|\ell(\tilde{F})|^2}{c_0^{-n/k}\|\ell\|_{c_0,k}^2}
	\leq \sup_\ell \frac{|\ell(\tilde{F})|^2}{c^{-n/k}\|\ell\|_{c,k}^2} = c^{n/k} \|F_{c,k}\|_{c,k}^2.
\end{equation*}

Since $F_{c,k}$ is the minimal $L^2$ extension and $\tilde{F}$ is another $L^2$ extension, it is clear that
\[ \|F_{c,k}\|_{c,k}^2 \leq \|\tilde{F}\|_{c,k}^2. \]
Therefore,
\[ c_0^{n/k}\|F_{c_0,k}\|_{c_0,k}^2 \leq c^{n/k}\|\tilde{F}\|_{c,k}^2, \quad \forall c>c_0. \]
Recall that $x\notin Y$ is a Lebesgue point for each $h_{ij}\in L^1(x+Q)$. Then $x$ is also a Lebesgue point for $|\tilde{F}|_h^2e^{-\psi} = \sum h_{ij}v_i\overline{v_j}e^{-\psi}$. Moreover, $|\tilde{F}(x)|_h=|v|_h=1$ and $\psi(x)=0$. After a change of coordinates, it follows from Lemma \ref{Lem:LebPtConv} that
\begin{equation} \label{Eq:ConvPt}
\lim_{c\to+\infty} c^{n/k}\|\tilde{F}\|_{c,k}^2 = \lim_{c\to+\infty} c^{n/k} \int_{x+Q} |\tilde{F}|_h^2 e^{-\psi-c|s|^{2k}} \dd\lambda = \Gamma\left(1+\frac{n}{k}\right) \Vol(Q).
\end{equation}
Therefore, for any $c_0>0$, we have
\begin{equation*}
	c_0^{n/k}\|F_{c_0,k}\|_{c_0,k}^2 \leq \Gamma\left(1+\frac{n}{k}\right) \Vol(Q).
\end{equation*}
Since $|s|<1$, we have
\begin{align*}
	c_0^{n/k}\|F_{c_0,k}\|_{c_0,k}^2 & = c_0^{n/k} \int_{x+Q} |F_{c_0,k}|_h^2e^{-\psi-c_0|s|^{2k}} \dd\lambda \\
	& \geq e^{-c_0}c_0^{n/k} \int_{x+Q} |F_{c_0,k}|_h^2e^{-\psi} \dd\lambda.
\end{align*}
We take $c_0=n/k$ to maximize the coefficient:
\begin{equation*}
	e^{-c_0}c_0^{n/k} = \left(\frac{n}{ek}\right)^{n/k}.
\end{equation*}
We write $F_{c_0,k}$ as $F_k$; then
\begin{equation*}
	\left(\frac{n}{ek}\right)^{n/k} \|F_k\|_\psi^2
	\leq \Gamma\left(1+\frac{n}{k}\right) \Vol(Q).
\end{equation*}

Notice that
\begin{gather*}
	\lim_{k\to+\infty} \Gamma\left(1+\frac{n}{k}\right) = \Gamma(1) = 1, \\
	\lim_{k\to+\infty} \left(\frac{n}{ek}\right)^{n/k} = \lim_{x\to0^+} (x/e)^x = 1.
\end{gather*}
By the preceding estimate and the two limits above, for any $\eps>0$, we know $\|F_k\|_\psi^2$ is uniformly bounded by $(1+\eps)\Vol(Q)$ for large $k$. By Lemma \ref{Lem:usc}, $h$ is locally bounded from below by continuous Hermitian metrics. Applying Montel's theorem and Fatou's lemma, we find a holomorphic section $F\in H^0(x+Q,E)$ such that $F(x)=v$ and
\begin{equation*}
	\int_{x+Q} |F|_h^2e^{-\psi} \dd\lambda \leq \Vol(Q).
\end{equation*}
Finally, we take $\psi=\eps|z-x|^2$ and let $\eps\to0^+$. Another application of Montel's theorem and Fatou's lemma gives the desired extension.\\

\textbf{Step 3. Deng--Ning--Wang--Zhou's method.}

Let $\xi$ be a local non-zero holomorphic section of $E^*$ on $U\subset\Omega$. We need to show that $\phi=\log|\xi|_{h^*}^2$ is a plurisubharmonic function on $U$. Fix a point $x\in U\setminus(Y\cup Z)$ with $\phi(x)>-\infty$ and a holomorphic ellipsoid $Q$ with $x+Q\Subset U\setminus Z$. Recall that
\begin{equation*}
|\xi(x)|_{h^*} := \sup\{|\inner{\xi(x),v}|: v\in E_x, |v|_h\leq 1  \}.
\end{equation*}
As $\det h(x)>0$ and $|\xi(x)|_{h^*}>0$, we can choose a vector $v\in E_x$ such that $|v|_h=1$ and $|\xi(x)|_{h^*} = |\inner{\xi(x),v}|$. By Step 2, there exists $F\in H^0(x+Q,E)$ such that $F(x)=v$ and
\[ \frac{1}{\Vol(Q)}\int_{x+Q} |F|_h^2 \dd\lambda \leq 1.\]
Then Jensen's inequality gives
\[ \frac{1}{\Vol(Q)} \int_{x+Q} 2\log|F|_h \dd\lambda \leq \log\left(\frac{1}{\Vol(Q)} \int_{x+Q} |F|_h^2 \dd\lambda\right) \leq 0. \]
Since $|\inner{\xi,F}_h| \leq |\xi|_{h^*} |F|_h$, whenever $\inner{\xi,F}_h\neq0$, we have
\[ \log|\xi|_{h^*} \geq \log|\inner{\xi,F}_h| - \log|F|_h. \]
Since the zero set of $\inner{\xi,F}_h$ has zero measure, integrating both sides yields
\begin{align*}
\frac{1}{\Vol(Q)} \int_{x+Q} \log|\xi|_{h^*} \dd\lambda & \geq \frac{1}{\Vol(Q)} \int_{x+Q} \log|\inner{\xi,F}_h| \dd\lambda - \frac{1}{\Vol(Q)} \int_{x+Q} \log|F|_h \dd\lambda \\
& \geq \log|\inner{\xi(x),F(x)}| = \log|\xi(x)|_{h^*},
\end{align*}
In the last inequality, we have used the plurisubharmonicity of $\log|\inner{\xi,F}_h|$. Hence, $\phi=\log|\xi|_{h^*}$ satisfies the mean-value inequality on $x+Q\subset U\setminus Z$, whenever $x\notin Y$. Recall that $\phi$ is strongly upper semi-continuous and $Y\subset\Omega\setminus Z$ has zero measure. It follows from Lemma \ref{Lem:aePSH} that $\phi$ is plurisubharmonic on $U\setminus Z$.

Since $Z$ is an analytic subset of $\Omega$ and $\phi$ is locally bounded from above on $\Omega$, it is well-known that $\phi|_{U\setminus Z}$ extends to a plurisubharmonic function on $U$. Since $\phi$ is strongly upper semi-continuous, it follows that $\phi$ itself is plurisubharmonic on $U$. This completes the proof.

\section{A Generalized Siu Lemma}\label{Sec:Siu-lem}

We would like to extend the arguments in Step 2 of Section \ref{Sec:Proof1} to prove a general optimal $L^2$ extension theorem for $L^2$-optimal singular Hermitian metrics. Most of the arguments can be used directly. The only difficulty lies in \eqref{Eq:ConvPt}, where we use a convergence result for Lebesgue points, which is available only for almost every point. In general, we would like the weighted integrals to converge to an integral on the given submanifold. To overcome this difficulty, as in Liu--Xiao--Yang--Zhou \cite{LXYZ26}, we use a generalized Siu lemma instead of Lemma \ref{Lem:LebPtConv}.

First, we recall the following generalized Siu lemma obtained by Zhou--Zhu \cite{ZhouZhu17}.

\begin{lemma}[\cite{ZhouZhu17}] \label{Lem:Siu}
Let $\phi(z',z'')$ be a plurisubharmonic function on $\BB^m\times\BB^{n-m}$ such that
\begin{equation*}
\int_{\BB^{n-m}} e^{-\phi(0,z'')} \dd\lambda_{z''} < +\infty.
\end{equation*}
Given nonnegative $\eta\in C_c^0(\BB^m\times\BB^{n-m})$, we have
\begin{align*}
\lim_{r\to0^+} \frac{1}{\Vol(\BB_r^m)} \int_{\BB^m_r\times\BB^{n-m}} \eta e^{-\phi} \dd\lambda
= \int_{\BB^{n-m}} \eta(0,z'')e^{-\phi(0,z'')} \dd\lambda_{z''}.
\end{align*}
If $n=m$, the condition is understood as $\phi(0)>-\infty$, and the conclusion becomes
\begin{equation*}
\lim_{r\to0^+} \frac{1}{\Vol(\BB_r^n)} \int_{\BB^n_r} \eta e^{-\phi} \dd\lambda
= \eta(0)e^{-\phi(0)}.
\end{equation*}
\end{lemma}

In analogy with Lemma \ref{Lem:LebPtConv}, we need the following variant of Lemma \ref{Lem:Siu}.

\begin{lemma} \label{Lem:GenSiuLoc}
Let $\phi$ be a plurisubharmonic function on $\BB^m\times\BB^{n-m}$ and let $\eta\geq0$ be a compactly supported continuous function on $\BB^m\times\BB^{n-m}$. Assume that
\begin{equation*}
\int_{\BB^m\times\BB^{n-m}} \eta e^{-\phi} \dd\lambda < +\infty \quad\text{and}\quad \int_{\BB^{n-m}} e^{-\phi(0,z'')} \dd\lambda_{z''} < +\infty.
\end{equation*}
Then for any positive integer $k$, we have
\begin{align*}
\lim_{c\to+\infty} c^{m/k} \int_{\BB^m\times\BB^{n-m}} \eta e^{-\phi-c|z'|^{2k}} \dd\lambda
= \Gamma\left(1+\frac{m}{k}\right) \frac{\pi^m}{m!} \int_{\BB^{n-m}} \eta(0,z'')e^{-\phi(0,z'')} \dd\lambda_{z''}.
\end{align*}
If $n=m$, the second condition is understood as $\phi(0)>-\infty$, and the conclusion becomes
\begin{equation*}
\lim_{c\to+\infty} c^{n/k} \int_{\BB^n} \eta e^{-\phi-c|z|^{2k}} \dd\lambda
= \Gamma\left(1+\frac{n}{k}\right) \frac{\pi^n}{n!} \eta(0)e^{-\phi(0)}.
\end{equation*}
\end{lemma}

\begin{proof}
For simplicity, we set
\begin{equation*}
C := \frac{\pi^m}{m!} \int_{\BB^{n-m}} \eta(0,z'')e^{-\phi(0,z'')} \dd\lambda_{z''}.
\end{equation*}
By Lemma \ref{Lem:Siu}, for any $\eps\in(0,1)$, there exists a constant $\delta>0$ such that
\begin{equation} \label{Eq:LBUB}
(1-\eps)C r^{2m} \leq \int_{\BB^m_r\times\BB^{n-m}} \eta e^{-\phi} \dd\lambda \leq (1+\eps)C r^{2m}, \quad \forall 0<r\leq\delta.
\end{equation}
In the following, we estimate the integrals over $\{|z'|<\delta\}$ and $\{|z'|\geq\delta\}$ separately.

By similar arguments as in Lemma \ref{Lem:LebPtConv}, we have
\begin{align*}
\mathbf{I} := c^{m/k} \int_{\{|z'|<\delta\}} \eta e^{-\phi-c|z'|^{2k}} \dd\lambda
= c^{m/k} \int_0^1 \left( \int_{\{|z'|<\min\{\delta,(\frac{1}{c}\ln\frac{1}{t})^{1/2k}\}\}} \eta e^{-\phi} \dd\lambda \right) \dd t.
\end{align*}
By the upper bound given in \eqref{Eq:LBUB},
\begin{align*}
\mathbf{I} & \leq c^{m/k} \int_0^1 (1+\eps)C \left(\frac{1}{c}\ln\frac{1}{t}\right)^{m/k} \dd t \\
& = (1+\eps)C \int_0^{+\infty} e^{-\tau} \tau^{m/k} \dd\tau = (1+\eps)\Gamma\left(1+\frac{m}{k}\right)C.
\end{align*}
By the lower bound given in \eqref{Eq:LBUB},
\begin{align*}
\mathbf{I} & \geq c^{m/k} \int_0^{\exp(-c\delta^{2k})} (1-\eps)C \delta^{2m} \dd t + c^{m/k} \int_{\exp(-c\delta^{2k})}^1 (1-\eps)C \left(\frac{1}{c}\ln\frac{1}{t}\right)^{m/k} \dd t \\
& = (1-\eps)C \delta^{2m} c^{m/k} e^{-c\delta^{2k}} + (1-\eps)C \int_0^{c\delta^{2k}} e^{-\tau} \tau^{m/k} \dd\tau.
\end{align*}
Since $c^{m/k} e^{-c\delta^{2k}}\to0$ and $c\delta^{2k}\to+\infty$ as $c\to+\infty$, the right hand side tends to $(1-\eps)\Gamma\left(1+\frac{m}{k}\right)C$ as $c\to+\infty$. Therefore,
\begin{equation} \label{Eq:LimInfSup}
(1-\eps)\Gamma\left(1+\frac{m}{k}\right)C \leq \varliminf_{c\to+\infty}\mathbf{I} \leq \varlimsup_{c\to+\infty}\mathbf{I} \leq (1+\eps)\Gamma\left(1+\frac{m}{k}\right)C.
\end{equation}

On the other hand,
\begin{equation*}
\mathbf{II} := c^{m/k} \int_{\{|z'|\geq\delta\}} \eta e^{-\phi-c|z'|^{2k}} \dd\lambda \leq c^{m/k} e^{-c\delta^{2k}} \int_{\{|z'|\geq\delta\}} \eta e^{-\phi} \dd\lambda.
\end{equation*}
Since $\eta e^{-\phi} \in L^1(\BB^m\times\BB^{n-m})$ and $c^{m/k} e^{-c\delta^{2k}}\to0$ as $c\to+\infty$, it follows that $\mathbf{II}\to0$ as $c\to+\infty$. Combining with \eqref{Eq:LimInfSup}, we see that
\begin{align*}
(1-\eps)\Gamma\left(1+\frac{m}{k}\right)C & \leq \varliminf_{c\to+\infty} c^{m/k} \int_{\BB^m\times\BB^{n-m}} \eta e^{-\phi-c|z'|^{2k}} \dd\lambda \\
& \leq \varlimsup_{c\to+\infty} c^{m/k} \int_{\BB^m\times\BB^{n-m}} \eta e^{-\phi-c|z'|^{2k}} \dd\lambda \leq (1+\eps)\Gamma\left(1+\frac{m}{k}\right)C.
\end{align*}
Since $\eps>0$ is arbitrary, this completes the proof.
\end{proof}

By a partition of unity, we have the following global version of Lemma \ref{Lem:GenSiuLoc}.

\begin{lemma} \label{Lem:GenSiuGlobal}
Let $(X,\omega)$ be a Hermitian manifold of dimension $n$. Let $s=(s_1,\ldots,s_m)$ be a tuple of holomorphic functions on $X$, where $1\leq m\leq n$. Assume that $S:=\{s=0\}\neq\emptyset$ and $\dd s_1\wedge\cdots\wedge \dd s_m\neq0$ on $S$. Let $\phi$ be a plurisubharmonic function on $X$ such that $e^{-\phi}|_S \in L_\loc^1(S)$. Let $\eta\geq0$ be a compactly supported upper semi-continuous function on $X$. Assume that
\begin{equation*}
\int_X \eta e^{-\phi} \dV_\omega < +\infty.
\end{equation*}
Then for any positive integer $k$, we have
\begin{equation*}
	\varlimsup_{c\to+\infty} c^{m/k} \int_X \eta e^{-\phi-c|s|^{2k}} \dV_\omega
	\leq \Gamma\left(1+\frac{m}{k}\right) \frac{(2\pi)^m}{m!} \int_S \frac{\eta e^{-\phi}}{|\dd s_1 \wedge\cdots\wedge \dd s_m|_\omega^2} \dd S.
\end{equation*}
\end{lemma}

\begin{proof}
First, we assume that $\eta$ is continuous.

Let $K := \supp\eta\cap S$; it is compact. If $K=\emptyset$, then $|s|\geq\eps>0$ on $\supp\eta$ for some $\eps>0$, and then
\begin{equation*}
	\left|c^{m/k} \int_X \eta e^{-\phi-c|s|^{2k}} \dV_\omega\right| \leq c^{m/k} e^{-c\eps^{2k}} \int_X \eta e^{-\phi} \dV_\omega \to 0 \qquad (c\to+\infty).
\end{equation*}
Hence we may assume $K\neq\emptyset$. For every $x\in K$, since $\dd s_1\wedge\cdots\wedge \dd s_m\neq0$ at $x$, we may choose a coordinate neighborhood $(U_x,z^{(x)})$ of $x$ such that $z^{(x)}_i=s_i$ ($1\leq i\leq m$). For convenience, we may assume that $U_x$ is a product of an $m$-dimensional ball and an $(n-m)$-dimensional ball:
\[ U_x = \left\{ z^{(x)}: \sqrt{\sum_{1\leq i\leq m}|z_i^{(x)}|^2} < p^{(x)}, \sqrt{\sum_{m+1\leq i\leq n}|z_i^{(x)}|^2} < q^{(x)} \right\}. \]
Since $K$ is compact, there exist finitely many points $x_1,\ldots,x_N\in K$ such that $K$ is contained in $W:=\bigcup_{\alpha=1}^NU_{x_\alpha}$. For simplicity, we write $U_\alpha:=U_{x_\alpha}$ and $z^{(\alpha)}:=z^{(x_\alpha)}$.

We choose smooth cutoff functions $\chi_\alpha$ on $X$ with $0\leq\chi_\alpha\leq1$, $\supp\chi_\alpha\subset U_\alpha$ and $\sum_{\alpha=1}^N\chi_\alpha\equiv1$ in a neighborhood of $K$. Let $\chi_0 := 1 - \sum_{\alpha=1}^N \chi_\alpha$. Since $\sum_{\alpha=0}^N\chi_\alpha\equiv1$ on $X$, we may write
\[ \eta = \sum_{\alpha=0}^N \eta_\alpha, \quad \text{where} \quad \eta_\alpha:=\chi_\alpha\eta. \]

Since $\supp\eta_0\cap S = \emptyset$, the same argument as above shows that
\begin{equation*}
\lim_{c\to+\infty} c^{m/k} \int_X \eta_0 e^{-\phi-c|s|^{2k}} \dV_\omega = 0.
\end{equation*}

Next, we fix an index $1\leq\alpha\leq N$. Since the following computations are carried out in a fixed coordinate chart $(U_\alpha,z^{(\alpha)})$, we will drop the superscript $^{(\alpha)}$ for simplicity. On $U_\alpha = \BB_p^m\times\BB_q^{n-m}$ we write $z=(z',z'')$, where $z' = (z_1,\ldots,z_m)=s$ and $z'' = (z_{m+1},\ldots,z_n)$. We write
\begin{equation*}
	\omega|_{U_\alpha} = \sqrt{-1}\sum_{i,j=1}^n \omega_{i\bar{j}}\dd z_i\wedge\dd\bar{z}_j.
\end{equation*}
Then the volume form of $(X,\omega)$ is locally given by
\begin{equation*}
	\dV_\omega = \frac{\omega^n}{n!} = 2^n \det(\omega_{i\bar{j}})_{1\leq i,j\leq n} \dd\lambda_z = \sigma_X(z) \dd\lambda_z,
\end{equation*}
and the induced volume form on $S$ is locally given by
\begin{equation*}
	\dd S = \frac{(\omega|_S)^{n-m}}{(n-m)!} = 2^{n-m} \det(\omega_{i\bar{j}})_{m+1\leq i,j\leq n} \dd\lambda_{z''} = \sigma_S(z'') \dd\lambda_{z''}.
\end{equation*}
Moreover, a linear algebra calculation gives
\begin{equation} \label{Eq:dsNorm}
	|\dd s_1\wedge\cdots\wedge \dd s_m|^2_\omega = \frac{\det(\omega_{i\bar j})_{m+1\leq i,j\leq n}}{\det(\omega_{i\bar j})_{1\leq i,j\leq n}}.
\end{equation}
Consequently,
\begin{equation*}
\sigma_X(0,z'')\dd\lambda_{z''} = \frac{2^m\dd S}{|\dd s_1\wedge\cdots\wedge \dd s_m|^2_\omega}.
\end{equation*}

In terms of the local coordinate $z=(z',z'')$ on $U_\alpha \supset\supp\eta_\alpha$, we have
\begin{equation*}
c^{m/k} \int_X \eta_\alpha e^{-\phi-c|s|^{2k}} \dV_\omega = c^{m/k} \int_{\BB_p^m\times\BB_q^{n-m}} \eta_\alpha(z) \sigma_X(z) e^{-\phi(z)-c|z'|^{2k}} \dd\lambda_z,
\end{equation*}
Since $e^{-\phi}|_S \in L_\loc^1(S)$, it is clear that
\[ \int_{\BB_q^{n-m}} e^{-\phi(0,z'')} \dd\lambda_{z''} < +\infty. \]
Applying Lemma \ref{Lem:GenSiuLoc} (with suitable scaling),
\begin{align*}
&\, \lim_{c\to+\infty} c^{m/k} \int_{\BB_p^m\times\BB_q^{n-m}} \eta_\alpha(z) \sigma_X(z) e^{-\phi(z)-c|z'|^{2k}} \dd\lambda_z \\
= &\, \Gamma\left(1+\frac{m}{k}\right)\frac{\pi^m}{m!} \int_{\BB_q^{n-m}} \eta_\alpha(0,z'') \sigma_X(0,z'') e^{-\phi(0,z'')} \dd\lambda_{z''} \\
= &\, \Gamma\left(1+\frac{m}{k}\right)\frac{\pi^m}{m!} \int_S \frac{2^m\eta_\alpha e^{-\phi}}{|\dd s_1\wedge\cdots\wedge \dd s_m|_\omega^2} \dd S.
\end{align*}
Summing over $\alpha=0,1,\ldots,N$ and using the identity $\sum_{\alpha=0}^N\eta_\alpha=\eta$, we conclude that
\begin{equation*}
	\lim_{c\to+\infty} c^{m/k} \int_X \eta e^{-\phi-c|s|^{2k}} \dV_\omega
	= \Gamma\left(1+\frac{m}{k}\right) \frac{(2\pi)^m}{m!} \int_S \frac{\eta e^{-\phi}}{|\dd s_1 \wedge\cdots\wedge \dd s_m|_\omega^2} \dd S.
\end{equation*}

In general, there exists a sequence $\{\eta_j\}$ of compactly supported continuous functions on $X$ decreasing to $\eta$. By the monotone convergence theorem,
\begin{equation*}
\lim_{j\to+\infty} \int_X \eta_j e^{-\phi} \dV_\omega = \int_X \eta e^{-\phi} \dV_\omega < +\infty.
\end{equation*}
Therefore, for $j\gg1$, we have $\eta_j e^{-\phi} \in L^1(X)$, and then
\begin{align*}
    \varlimsup_{c\to+\infty} c^{m/k} \int_X \eta e^{-\phi-c|s|^{2k}} \dV_\omega
	& \leq \lim_{c\to+\infty} c^{m/k} \int_X \eta_j e^{-\phi-c|s|^{2k}} \dV_\omega \\
	& = \Gamma\left(1+\frac{m}{k}\right) \frac{(2\pi)^m}{m!} \int_S \frac{\eta_j e^{-\phi}}{|\dd s_1 \wedge\cdots\wedge \dd s_m|_\omega^2} \dd S.
\end{align*}
Then we complete the proof by letting $j\to+\infty$ and applying the monotone convergence theorem.
\end{proof}

\begin{remark}
For convenience, we give a proof of \eqref{Eq:dsNorm}. We choose a coordinate chart $(U,z)$ around a point of $S$ such that $z_i=s_i$ ($1\leq i\leq m$); this is possible since $\dd s_1\wedge\cdots\wedge \dd s_m\neq0$ on $S$. We write $z'=(z_1,\ldots,z_m)$, $z''=(z_{m+1},\ldots,z_n)$. Write
\[ \omega = \sqrt{-1}\sum_{i,j=1}^n \omega_{i\bar j}\dd z_i\wedge\dd\bar{z}_j. \]
Let $(\omega^{i\bar j})_{1\leq i,j\leq n}$ be the inverse matrix of $(\omega_{i\bar j})_{1\leq i,j\leq n}$. The Hermitian metric induced by $\omega$ on $(1,0)$-forms has matrix $(\omega^{i\bar j})$. Therefore,
\begin{equation*}
	|\dd s_1\wedge\cdots\wedge \dd s_m|^2_\omega = \det\big(\langle \dd s_i,\dd s_j\rangle_\omega\big)_{1\leq i,j\leq m} = \det(\omega^{i\bar j})_{1\leq i,j\leq m}.
\end{equation*}
Write the metric matrix in blocks
\[ (\omega_{i\bar j})_{1\leq i,j\leq n} = \begin{pmatrix} A & B \\ B^* & C \end{pmatrix}, \quad A=(\omega_{i\bar j})_{1\leq i,j\leq m}, \quad C=(\omega_{i\bar j})_{m+1\leq i,j\leq n}. \]
Since $(\omega_{i\bar j})$ is positive definite, its Schur complement $A-BC^{-1}B^*$ is positive definite, and the top-left $m\times m$ block of $(\omega^{i\bar j})$ is $(A-BC^{-1}B^*)^{-1}$. Using 
\[ \det(\omega_{i\bar j})=\det C\cdot\det(A-BC^{-1}B^*), \]
we get
\[ \det(\omega^{i\bar j})_{1\leq i,j\leq m} = \det\big((A-BC^{-1}B^*)^{-1}\big) = \frac{\det C}{\det(\omega_{i\bar j})_{1\leq i,j\leq n}}. \]
Thus
\begin{equation*}
	|\dd s_1\wedge\cdots\wedge \dd s_m|^2_\omega = \frac{\det(\omega_{i\bar j})_{m+1\leq i,j\leq n}}{\det(\omega_{i\bar j})_{1\leq i,j\leq n}}.
\end{equation*}
\end{remark}

\section{An Optimal $L^2$ Extension Theorem} \label{Sec:Proof2}

In this section, we prove Theorem \ref{Thm:OptExt}. We first make some necessary reductions. Then we repeat the arguments in Step 2 of Section \ref{Sec:Proof1}, with Lemma \ref{Lem:GenSiuGlobal} in place of Lemma \ref{Lem:LebPtConv}.\\

\textbf{Step 1.1. Reduction: $\psi$ is smooth and strictly plurisubharmonic.}

Since $X$ is Stein and $\psi$ is plurisubharmonic, there exists a sequence of smooth strictly plurisubharmonic functions $\{\psi_l\}$ decreasing to $\psi$ everywhere. Assume that, for every $l$, there exists an $F_l \in H^0(X, K_X\otimes E)$ with $F_l|_S = f$ and
\begin{equation*}
	\int_X |F_l|_{\omega,h}^2 e^{-\psi_l} \dV_\omega \leq \frac{(2\pi)^m}{m!} \int_S \frac{|f|_{\omega,h}^2e^{-\psi_l}}{|\dd s_1 \wedge\cdots\wedge \dd s_m|_\omega^2} \dV_S.
\end{equation*}
By Lemma \ref{Lem:usc}, the metric $h$ is locally bounded from below by continuous Hermitian metrics. Then Montel's theorem shows that there exists a subsequence of $\{F_l\}$ that converges uniformly on every compact subset of $X$ to some $F\in H^0(X,K_X\otimes E)$ satisfying $F|_S = f$. Using Fatou's lemma, it is clear that
\begin{equation*}
\int_X |F|_{\omega,h}^2 e^{-\psi} \dV_\omega \leq \frac{(2\pi)^m}{m!} \int_S \frac{|f|_{\omega,h}^2e^{-\psi}}{|\dd s_1 \wedge\cdots\wedge \dd s_m|_\omega^2} \dV_S.
\end{equation*}
Therefore, we may simply assume that $\psi$ is smooth and strictly plurisubharmonic.\\

\textbf{Step 1.2. Reduction: $E\to X$ is trivial, $\det h$ is locally integrable on $X$ and $S$.}

By the regularity assumptions on $h$, Theorem \ref{Thm:GrifPos} shows that $(E,h)$ is Griffiths semi-positive. According to Lemma \ref{Lem:dethPSH}, the local weight
\[ \phi:=-\log\det h \]
of $(\det E,\det h)$ is plurisubharmonic. Then the multiplier ideal sheaf $\calI(\det h)=\calI(\phi)$ is coherent, and
\[ A_1 := \supp \big(\calO_X/\calI(\det h)\big) = \{x\in X: \det h = e^{-\phi} \text{ is NOT integrable at } x \} \]
is an analytic subset of $X$. By assumption, $\phi>-\infty$ somewhere on $S$, and hence $A_1\neq X$.

Similarly, when restricting to the submanifold $S$, there exists a proper analytic subset $A_2\subset S$ such that $\det h|_S = \exp(-\phi|_S)$ is locally integrable on $S\setminus A_2$. Clearly, $A_2$ can be viewed as an analytic subset of $X$.

For each connected component $S_\alpha$ of $S$, we choose a point $x_\alpha\in S_\alpha$ such that $\phi(x_\alpha)>-\infty$. Clearly, $x_\alpha\notin (A_1\cup A_2)$. For each $\alpha$, we choose a basis $\{ v_1^{(\alpha)},\ldots,v_r^{(\alpha)} \}$ of $E_{x_\alpha}$. Since $\{x_\alpha\}_\alpha$ is a discrete subset of the Stein manifold $X$, by the Oka--Cartan extension theorem, there exist holomorphic sections $e_1,\ldots,e_r\in H^0(X,E)$ such that $e_j(x_\alpha)=v_j^{(\alpha)}$ ($\forall \alpha,\forall j$). Then
\[ A_3 := \{ z\in X: e_1(z)\wedge\cdots\wedge e_r(z)=0 \} \]
is an analytic subset of $X$, and $e_1,\ldots,e_r$ form a holomorphic frame of $E$ on $X\setminus A_3$.

Now, $A:=A_1\cup A_2\cup A_3$ is an analytic subset of $X$, and $x_\alpha\notin A$. We construct a holomorphic function $g\in\calO(X)$ such that $g|_A\equiv0$ and $g(x_\alpha)\neq0$ for any $\alpha$. Let $Z:=\{g=0\}$. Then $\Omega := X\setminus Z$ is Stein, $E\to\Omega$ is trivial, and $\det h = e^{-\phi}$ is locally integrable on both $\Omega$ and $S\cap\Omega$.

As $x_\alpha\notin Z$, it is clear that $Z\cap S_\alpha$ is a proper analytic subset of $S_\alpha$, and $\det h\not\equiv+\infty$ on $S_\alpha\cap\Omega$. By Lemma \ref{Lem:Coherent}, $\calE(h)$ is coherent, and then $\supp \big(\calO(E)/\calE(h)\big)$ is a proper analytic subset of $X$. In particular, $\calE(h)_x=\calO(E)_x$ for every $x\in\Omega$ outside a proper analytic subset. Hence, the non-degeneracy assumptions on $h$ still hold on $\Omega$.

Assume that there exists an $F\in H^0(\Omega, K_X\otimes E)$ with $F|_{S\cap\Omega} = f$ and
\begin{equation*}
	\int_\Omega |F|_{\omega,h}^2 e^{-\psi} \dV_\omega \leq \frac{(2\pi)^m}{m!} \int_{S\cap \Omega} \frac{|f|_{\omega,h}^2e^{-\psi}}{|\dd s_1 \wedge\cdots\wedge \dd s_m|_\omega^2} \dV_S.
\end{equation*}
Since $h$ is locally bounded from below by continuous Hermitian metrics, the coefficients of $F$ in a local trivialization are $L_\loc^2$ functions. By the $L^2$ removable theorem, $F$ extends holomorphically across $Z$. By construction, $Z$ is a proper analytic subset of $X$, and $Z\cap S_\alpha$ is a proper analytic subset of $S_\alpha$. Then it is clear that $F|_S=f$ and
\begin{equation*}
	\int_X |F|_{\omega,h}^2 e^{-\psi} \dV_\omega \leq \frac{(2\pi)^m}{m!} \int_S \frac{|f|_{\omega,h}^2e^{-\psi}}{|\dd s_1 \wedge\cdots\wedge \dd s_m|_\omega^2} \dV_S.
\end{equation*}
Therefore, replacing $X$ by $\Omega$, we may simply assume that $E\to X$ is trivial, $\det h = e^{-\phi}$ is locally integrable on $X$ and $S$.\\

\textbf{Step 2.1. Reduction: $L^2$ extension on relatively compact Stein subdomains.}

By the above reduction steps, we may assume that $\psi$ is smooth and strictly plurisubharmonic, $E\to X$ is trivial, and $\det h = e^{-\phi}$ is locally integrable on $X$ and $S$. We fix a global holomorphic frame $(e_1,\ldots,e_r)$ of $E$. Then we identify $E$ with $\underline{\CC^r}$ and identify $h$ with its coefficient matrix $(h_{ij})$, where $h_{ij}=\inner{e_i,e_j}_h$.

By Theorem \ref{Thm:GrifPos}, $h$ is Griffiths semi-positive, and then $\phi=-\log\det h$ is plurisubharmonic. By Lemma \ref{Lem:hdeth}, $\frac{h}{\det h}$ is Griffiths semi-negative. In particular, for any holomorphic section $u$ of $E$, the function $|u|_{\hdeth}^2$ is plurisubharmonic.

By the Oka--Cartan extension theorem, there exists an $\tilde{F} \in H^0(X,K_X\otimes E)$ such that $\tilde{F}|_S=f$. We write
\[ |\tilde{F}|_{\omega,h}^2 = |\tilde{F}|_{\omega,\hdeth}^2 e^{-\phi}, \]
where the first factor is locally bounded and the second factor is locally integrable. Hence, $|\tilde{F}|_{\omega,h}^2$ is locally integrable on $X$. We choose an increasing sequence of Stein subdomains $\{\Omega_\nu\}$ such that $\Omega_\nu \Subset \Omega_{\nu+1} \Subset X$ and $\cup_\nu \Omega_\nu = X$. Clearly,
\[ \int_{\Omega_\nu} |\tilde{F}|_{\omega,h}^2 e^{-\psi} \dV_\omega < +\infty. \]

Assume that, for every $\nu$, there exists an $F_\nu \in H^0(\Omega_\nu, K_X\otimes E)$ with $F_\nu|_{S\cap\Omega_\nu} = f$ and
\begin{equation*}
	\int_{\Omega_\nu} |F_\nu|_{\omega,h}^2 e^{-\psi} \dV_\omega \leq \frac{(2\pi)^m}{m!} \int_S \frac{|f|_{\omega,h}^2e^{-\psi}}{|\dd s_1 \wedge\cdots\wedge \dd s_m|_\omega^2} \dV_S.
\end{equation*}
Then the theorem would follow by an application of Montel's theorem and Fatou's lemma. Therefore, to prove the theorem, it suffices to construct a holomorphic section $F\in H^0(\Omega, K_\Omega\otimes E)$ for each Stein domain $\Omega\Subset X$ with $S\cap \Omega\neq\emptyset$ such that $F|_{S\cap\Omega}=f$ and
\begin{equation} \label{Eq:Goal}
	\int_\Omega |F|_{\omega,h}^2 e^{-\psi} \dV_\omega \leq \frac{(2\pi)^m}{m!} \int_S \frac{|f|_{\omega,h}^2e^{-\psi}}{|\dd s_1 \wedge\cdots\wedge \dd s_m|_\omega^2} \dV_S =: C.
\end{equation}

\vskip1em

\textbf{Step 2.2. Berndtsson--Lempert's method.}

For every positive integer $k$ and positive real $c$, we set
\begin{equation*}
	\Psi_{c,k} = \psi + c|s|^{2k}.
\end{equation*}
We consider the following Hilbert spaces of holomorphic sections as in Section \ref{Sec:Mono},
\begin{equation*}
	\calH_\psi := \left\{ f\in H^0(\Omega,K_\Omega\otimes E): \|f\|_\psi^2 = \int_\Omega |f|^2_{\omega,h}e^{-\psi} \dV_\omega < +\infty \right\}
\end{equation*}
and
\begin{equation*}
	\calH_{c,k} := \left\{ f\in H^0(\Omega,K_\Omega\otimes E): \|f\|_{c,k}^2 = \int_\Omega |f|^2_{\omega,h}e^{-\Psi_{c,k}} \dV_\omega < +\infty \right\}.
\end{equation*}
Since $|s|$ is bounded, $\calH_{c,k}$ equals $\calH_\psi$ as a vector space. We also denote by $\Inner{\cdot,\cdot}_{c,k}$ and $\Inner{\cdot,\cdot}_\psi$ the inner products of $\calH_{c,k}$ and $\calH_\psi$. Since $\Omega\Subset X$, it is clear that $\tilde{F} \in \calH_\psi$.

In the following, we consider continuous linear functionals $\ell$ on $\calH_\psi$ which are finite linear combinations of point evaluations at points of $S\cap\Omega$, i.e.,
\begin{equation} \label{Eq:def-ell}
	\ell = \sum_{j=1}^N \beta_j: \quad g \in \calH_\psi \mapsto \sum_{j=1}^N \inner{\beta_j, g(x_j)} \in \CC,
\end{equation}
where
\begin{equation*}
	N\geq1, \quad x_j\in S\cap\Omega, \quad \beta_j\in (K_\Omega\otimes E)_{x_j}^*.
\end{equation*}
By Lemma \ref{Lem:Monotone}, for any $0<c_0<c$, we have
\begin{equation} \label{Eq:ell-norm-ineq}
	c_0^{-m/k} \|\ell\|_{c_0,k}^2 \geq c^{-m/k} \|\ell\|_{c,k}^2.
\end{equation}

We define
\[ \calI := \{g\in \calH_\psi: g|_{S\cap\Omega}=0\}, \]
which is a closed subspace of $\calH_{c,k}$. Note that $\tilde{F}\in \calH_\psi$ and $\tilde{F}|_S=f$. We denote by $F_{c,k}$ the orthogonal projection of $\tilde{F}$ onto $\calH_{c,k} \ominus \calI$. Then $F_{c,k}$ is the minimal $L^2$ extension of $f\in H^0(S\cap\Omega,(K_\Omega\otimes E)|_S)$ in $\calH_{c,k}$.

For any continuous linear functional $\ell$ of the form \eqref{Eq:def-ell}, it is clear that $\ell$ vanishes on $\calI$. Moreover, if $g\in\calH_{c,k}$ satisfies $\ell(g)=0$ for all such $\ell$, then $g\in\calI$. Therefore, the Riesz representatives of such $\ell$ in $\calH_{c,k}$ constitute a dense subset of $\calH_{c,k} \ominus \calI$. As a consequence,
\begin{equation*}
	\|F_{c,k}\|_{c,k}^2 = \sup_\ell \frac{|\ell(\tilde{F})|^2}{\|\ell\|_{c,k}^2}.
\end{equation*}
Combining this with the inequality \eqref{Eq:ell-norm-ineq}, for any $0<c_0<c$, we have
\begin{equation*}
	c_0^{m/k}\|F_{c_0,k}\|_{c_0,k}^2 = \sup_{\ell} \frac{|\ell(\tilde{F})|^2}{c_0^{-m/k}\|\ell\|_{c_0,k}^2}
	\leq \sup_{\ell} \frac{|\ell(\tilde{F})|^2}{c^{-m/k}\|\ell\|_{c,k}^2} = c^{m/k} \|F_{c,k}\|_{c,k}^2.
\end{equation*}

Since $F_{c,k}$ is the minimal $L^2$ extension and $\tilde{F}$ is another $L^2$ extension, it is clear that
\[ \|F_{c,k}\|_{c,k}^2 \leq \|\tilde{F}\|_{c,k}^2. \]
Therefore,
\begin{equation} \label{Eq:Monotone}
c_0^{m/k}\|F_{c_0,k}\|_{c_0,k}^2 \leq c^{m/k}\|\tilde{F}\|_{c,k}^2, \quad \forall c>c_0.
\end{equation}

\vskip1em

\textbf{Step 2.3. Generalized Siu's lemma.}

Recall that $\psi$, $s$, $\tilde{F}$ are defined on $X \Supset \Omega$, and $\phi=-\log\det h$ is plurisubharmonic. We choose a cutoff function $\chi\in C_c^0(X)$ such that $0\leq\chi\leq1$ on $X$ and $\chi\equiv1$ on $\Omega$. We define
\[ \eta = \chi |\tilde{F}|_{\omega,\hdeth}^2 e^{-\psi}, \]
which is upper semi-continuous and compactly supported. Notice that
\begin{equation*}
\int_X \eta e^{-\phi} \dV_\omega = \int_X \chi|\tilde{F}|_{\omega,h}^2e^{-\psi} \dV_\omega < +\infty.
\end{equation*}
By the reduction steps, $e^{-\phi}|_S$ is locally integrable on $S$. According to Lemma \ref{Lem:GenSiuGlobal},
\begin{align*}
	\varlimsup_{c\to+\infty} c^{m/k} \int_X \chi|\tilde{F}|_{\omega,h}^2e^{-\psi-c|s|^{2k}} \dV_\omega
    & = \varlimsup_{c\to+\infty} c^{m/k} \int_X \eta e^{-\phi-c|s|^{2k}} \dV_\omega \\
    & \leq \frac{(2\pi)^m}{m!} \Gamma\left(1+\frac{m}{k}\right) \int_S \frac{\eta e^{-\phi}}{|\dd s_1 \wedge\cdots\wedge \dd s_m|_\omega^2} \dV_S \\
	& = \frac{(2\pi)^m}{m!} \Gamma\left(1+\frac{m}{k}\right) \int_S \frac{\chi|f|_{\omega,h}^2e^{-\psi}}{|\dd s_1 \wedge\cdots\wedge \dd s_m|_\omega^2} \dV_S.
\end{align*}
Since $0\leq\chi\leq1$ on $X$ and $\chi\equiv1$ on $\Omega$, it follows that
\begin{equation*}
\varlimsup_{c\to+\infty} c^{m/k} \int_\Omega |\tilde{F}|_{\omega,h}^2e^{-\psi-c|s|^{2k}} \dV_\omega \leq \frac{(2\pi)^m}{m!} \Gamma\left(1+\frac{m}{k}\right) \int_S \frac{|f|_{\omega,h}^2e^{-\psi}}{|\dd s_1 \wedge\cdots\wedge \dd s_m|_\omega^2} \dV_S.
\end{equation*}
Combining with \eqref{Eq:Monotone}, for any $c_0>0$, we have
\begin{equation}
	c_0^{m/k}\|F_{c_0,k}\|_{c_0,k}^2 \leq \Gamma\left(1+\frac{m}{k}\right) C.
\end{equation}
Here, $C$ is the constant defined in \eqref{Eq:Goal}.

Since $|s|<1$, we have
\begin{align*}
	c_0^{m/k}\|F_{c_0,k}\|_{c_0,k}^2 & = c_0^{m/k} \int_\Omega |F_{c_0,k}|_{\omega,h}^2e^{-\psi-c_0|s|^{2k}} \dV_\omega \\
	& \geq e^{-c_0}c_0^{m/k} \int_\Omega |F_{c_0,k}|_{\omega,h}^2e^{-\psi} \dV_\omega.
\end{align*}
We take $c_0=m/k$ to maximize the coefficient:
\begin{equation*}
	e^{-c_0}c_0^{m/k} = \left(\frac{m}{ek}\right)^{m/k}.
\end{equation*}
We write $F_{c_0,k}$ as $F_k$; then
\begin{equation}
	\left(\frac{m}{ek}\right)^{m/k} \|F_k\|_\psi^2
	\leq \Gamma\left(1+\frac{m}{k}\right) C.
\end{equation}

Notice that
\begin{gather*}
	\lim_{k\to+\infty} \Gamma\left(1+\frac{m}{k}\right) = \Gamma(1) = 1, \\
	\lim_{k\to+\infty} \left(\frac{m}{ek}\right)^{m/k} = \lim_{x\to0^+} (x/e)^x = 1.
\end{gather*}
By the preceding estimate and the two limits above, for any $\eps>0$, we know $\|F_k\|_\psi^2$ is uniformly bounded by $(1+\eps)C$ for large $k$. Applying Montel's theorem and Fatou's lemma, we find a holomorphic section $F\in H^0(\Omega,K_\Omega\otimes E)$ such that $F|_{S\cap\Omega}=f$ and
\begin{equation}
	\int_\Omega |F|_{\omega,h}^2e^{-\psi} \dV_\omega \leq C.
\end{equation}
This completes the proof.


\begin{thebibliography}{99}
\bibitem{Berndtsson09} B. Berndtsson,
\newblock Curvature of vector bundles associated to holomorphic fibrations.
\newblock {\em Ann. of Math. (2)}, 169(2):531--560 (2009).

\bibitem{BP08} B. Berndtsson, M. P\u{a}un,
\newblock Bergman kernels and the pseudoeffectivity of relative canonical bundles.
\newblock {\em Duke Math. J.}, 145(2):341--378 (2008).

\bibitem{BL16} B. Berndtsson, L. Lempert,
\newblock A proof of the Ohsawa--Takegoshi theorem with sharp estimates.
\newblock {\em J. Math. Soc. Japan}, 68(4):1461--1472 (2016).

\bibitem{Blocki13} Z. B{\l}ocki,
\newblock Suita conjecture and the Ohsawa--Takegoshi extension theorem.
\newblock {\em Invent. Math.}, 193(1):149--158 (2013).

\bibitem{Cataldo98} M. A. A. de Cataldo,
\newblock Singular Hermitian metrics on vector bundles.
\newblock {\em J. Reine Angew. Math.}, 502:93--122 (1998).

\bibitem{Dem82} J.-P. Demailly,
\newblock Estimations $L^2$ pour l'op\'erateur $\bar\partial$ d'un fibr\'e vectoriel holomorphe semi-positif au-dessus d'une vari\'et\'e k\"ahl\'erienne compl\`ete.
\newblock {\em Ann. Sci. \'Ecole Norm. Sup. (4)}, 15(3):457--511 (1982).

\bibitem{DNW21} F.S. Deng, J.F. Ning, Z.W. Wang,
\newblock Characterizations of plurisubharmonic functions.
\newblock {\em Sci. China Math.}, 64(9):1959--1970 (2021).

\bibitem{DNWZ23} F.S. Deng, J.F. Ning, Z.W. Wang, X.Y. Zhou,
\newblock Positivity of holomorphic vector bundles in terms of $L^p$-estimates for $\bar\partial$.
\newblock {\em Math. Ann.}, 385:575--607 (2023).

\bibitem{DWZZ24} F.S. Deng, Z.W. Wang, L.Y. Zhang, X.Y. Zhou,
\newblock New characterization of plurisubharmonic functions and positivity of direct image sheaves.
\newblock {\em Amer. J. Math.}, 146(3):751--768 (2024).

\bibitem{DengZhang21} F.S. Deng, X.J. Zhang,
\newblock Characterizations of curvature positivity of Riemannian vector bundles and convexity or pseudoconvexity of bounded domains in $\mathbb{R}^n$ or $\mathbb{C}^n$ in terms of $L^2$-estimate of $d$ or $\bar\partial$ equation.
\newblock {\em J. Funct. Anal.}, 281(9):109184 (2021).

\bibitem{GMY} Q.A. Guan, Z.T. Mi, Z. Yuan,
\newblock Optimal $L^2$ extension for holomorphic vector bundles with singular Hermitian metrics.
\newblock {\em Peking Math. J.} 9(1):105--193 (2026).

\bibitem{GuanZhou12} Q.A. Guan, X.Y. Zhou,
\newblock Optimal constant problem in the $L^2$ extension theorem.
\newblock {\em C. R. Math. Acad. Sci. Paris}, 350(15--16):753--756 (2012).

\bibitem{GuanZhou15} Q.A. Guan, X.Y. Zhou,
\newblock A solution of an $L^2$ extension problem with an optimal estimate and applications.
\newblock {\em Ann. of Math. (2)}, 181(3):1139--1208 (2015).

\bibitem{Hor65} L. H\"ormander,
\newblock $L^2$ estimates and existence theorems for the $\bar\partial$ operator.
\newblock {\em Acta Math.}, 113:89--152 (1965).

\bibitem{HosonoInayama} G. Hosono, T. Inayama,
\newblock A converse of H\"ormander's $L^2$-estimate and new positivity notions for vector bundles.
\newblock {\em Sci. China Math.}, 64(8):1745--1756 (2021).

\bibitem{Inayama21} T. Inayama,
\newblock From H\"ormander's $L^2$-estimates to partial positivity.
\newblock {\em C. R. Math. Acad. Sci. Paris}, 359(2):169--179 (2021).

\bibitem{Inayama22} T. Inayama,
\newblock Nakano positivity of singular Hermitian metrics and vanishing theorems of Demailly--Nadel--Nakano type.
\newblock {\em Algebr. Geom.}, 9(1):69--92 (2022).

\bibitem{InayamaMatsumura} T. Inayama, S.-i. Matsumura,
\newblock Nakano positivity of singular Hermitian metrics: approximations and applications.
\newblock {\em J. Funct. Anal.}, 290(1):111206 (2026).

\bibitem{GTM191} S. Lang,
\newblock {\em Fundamentals of differential geometry}.
\newblock Graduate Texts in Mathematics, 191, Springer, New York (1999).

\bibitem{LMNZ1} Z. Li, X.K. Meng, J.F. Ning, X.Y. Zhou,
\newblock A converse to the Skoda $L^2$ division theorem.
\newblock {\em Adv. Math.}, doi:10.1016/j.aim.2026.111353 (2026); arXiv:2405.18713 (2024).

\bibitem{LMNZ2} Z. Li, X.K. Meng, J.F. Ning, X.Y. Zhou,
\newblock A converse to the Skoda $L^2$ division theorem II.
\newblock arXiv:2609.33300 (2026).

\bibitem{LiXuZhou} Z. Li, W. Xu, X.Y. Zhou,
\newblock On the positivity of direct image bundles II.
\newblock {\em Izv. Math.}, 90(4):703--722 (2026).

\bibitem{Liu25} Z. Liu,
\newblock An optimal $L^2$ extension for continuous $L^2$-optimal Hermitian metrics.
\newblock arXiv:2506.22840 (2025).

\bibitem{Liu25v2} Z. Liu,
\newblock Convolution regularization preserves the $L^2$-estimate property for $(1,n)$-forms.
\newblock arXiv:2506.22834v2 (2026).

\bibitem{LXYZ26} Z. Liu, B. Xiao, H. Yang, X.Y. Zhou,
\newblock Multiplier submodule sheaves, $L^2$ extension and a problem of Lempert.
\newblock {\em J. Reine Angew. Math.}, 833:111--157 (2026).

\bibitem{LiuZhang2} Z. Liu, X.J. Zhang,
\newblock Skoda's $L^2$ division theorem for $L^2$-optimal pairs.
\newblock arXiv:2411.15670v2 (2026), accepted for publication in {\em Analysis \& PDE}.

\bibitem{LZ26} Z. Liu, X.J. Zhang,
\newblock From the optimal $L^2$-estimates $(p,n)$ and $(n,p)$-forms to uniform Griffiths $p$-positivity via convolution and restriction.
\newblock arXiv:2610.28236 (2026).

\bibitem{Mat26} S.-i. Matsumura,
\newblock A characterization of Griffiths semipositivity by top-degree optimal $\bar\partial$-estimates.
\newblock arXiv:2610.25900 (2026).

\bibitem{OT87} T. Ohsawa, K. Takegoshi,
\newblock On the extension of $L^2$ holomorphic functions.
\newblock {\em Math. Z.}, 195(2):197--204 (1987).

\bibitem{PT18} M. P\u{a}un, S. Takayama,
\newblock Positivity of twisted relative pluricanonical bundles and their direct images.
\newblock {\em J. Algebraic Geom.}, 27(2):211--272 (2018).

\bibitem{Rau15} H. Raufi,
\newblock Singular Hermitian metrics on holomorphic vector bundles.
\newblock {\em Ark. Mat.}, 53(2):359--382 (2015).

\bibitem{Sko72} H. Skoda,
\newblock Application des techniques $L^2$ \`a{} la th\'eorie des id\'eaux d'une alg\`ebre de fonctions holomorphes avec poids.
\newblock {\em Ann. Sci. \'Ecole Norm. Sup. (4)}, 5(4):545--579 (1972).

\bibitem{Sko78} H. Skoda,
\newblock Morphismes surjectifs de fibr\'es vectoriels semi-positifs.
\newblock {\em Ann. Sci. \'Ecole Norm. Sup. (4)}, 11(4):577--611 (1978).

\bibitem{Watanabe} Y. Watanabe,
\newblock Curvature operator of holomorphic vector bundles and $L^2$-estimate condition for $(n,q)$ or $(p,n)$-forms.
\newblock {\em Tohoku Math. J. (2)}, 77(4):445--471 (2025).

\bibitem{ZhouZhu17} X.Y. Zhou, L.F. Zhu,
\newblock A generalized Siu's lemma. 
\newblock {\em Math. Res. Lett.}, 24(6):1897--1913 (2017).

\end{thebibliography}
\end{document}